\documentclass[lettersize,journal]{IEEEtran}
\usepackage{cite}
\usepackage{amsmath,amssymb,amsfonts}
\usepackage{graphicx}
\usepackage{textcomp}
\usepackage{float}
\usepackage{multicol}
\usepackage{amsmath}
\usepackage{amsthm}
\usepackage{amssymb}
\usepackage{amsfonts}
\usepackage{graphicx}
\usepackage{subfigure}
\usepackage{url}
\usepackage{booktabs}
\usepackage{float}
\usepackage{color}
\usepackage{bm}

\newtheorem{assmp}{\bf Assumption}

\newtheorem{pro}{\bf Problem}

\newtheorem{rem}{\bf Remark}

\newtheorem{lem}{\bf Lemma}

\newtheorem{thm}{\bf Theorem}

\newtheorem{defin}{\bf Definition}

\newtheorem{prop}{\bf Proposition}

\newcommand{\EQ}{\begin{eqnarray}}
\newcommand{\EN}{\end{eqnarray}}
\newcommand{\EQQ}{\begin{eqnarray*}}
\newcommand{\ENN}{\end{eqnarray*}}

\ifCLASSINFOpdf
\else
\fi

\usepackage{mathrsfs}
\usepackage{amsmath}

\usepackage{caption}
\usepackage{subfigure}

\usepackage{array}

\begin{document}
\title{Cooperative Output Regulation for a Class of Uncertain Nonlinear Multi-Agent Systems with Prescribed Performance}


\author{Cheng Peng, Jie Huang~\IEEEmembership{Life Fellow,~IEEE}
\thanks{This work was supported  by the Research Grants Council of the Hong Kong Special Administrative Region under grant No. 14203924.}
\thanks{The authors are with the Department of Mechanical and Automation
	Engineering, The Chinese University of Hong Kong, Hong Kong (e-mail:
	jhuang@mae.cuhk.edu.hk.  Corresponding author.)}}

\maketitle
\begin{abstract}
	In this article, we study the cooperative output regulation problem with prescribed performance for a class of nonlinear uncertain multi-agent systems. The problem not only requires the tracking error to tend to $0$ asymptotically, but also imposes the performance constraints on the transient response of the tracking error. By combining the barrier Lyapunov function (BLF) technique, the distributed internal model principle, and the generalized Barbalat’s lemma, we construct a time-varying distributed state feedback control law that solves this problem with the tracking error satisfying the prescribed constraints for all time as long as the initial tracking error satisfies the prescribed constraints. Unlike existing results where the tracking error is only guaranteed to be uniformly bounded, our approach achieves exact asymptotic tracking and disturbance rejection. An application of our approach to the multiple generalized Lorenz systems illustrates the effectiveness of our approach.
\end{abstract}

\IEEEpeerreviewmaketitle

\section{Introduction}
\IEEEPARstart{T}{he} output regulation problem has attracted significant attention since the 1970s \cite{Huang2018}, \cite{IB}, \cite{Wonham1985}.
The cooperative output regulation problem is an extension of the output regulation problem from a single plant to multi-agent systems. The objective of the cooperative output regulation is to design a distributed control law so that the output of every follower is able to asymptotically track a class of reference trajectories and reject a class of disturbances generated by an exosystem called leader system. To achieve this objective, two methods have been  developed: the distributed observer method and the distributed internal model method. In particular, the distributed internal model method is effective in dealing with uncertain nonlinear multi-agent systems. For example,
the distributed internal model method is developed to handle the cooperative output regulation problem for multiple nonlinear systems  with unity relative degree in \cite{Dong2014ASME} and with high relative degree in \cite{Dong2014}, and is further  extended to the case where the exosystem is unknown \cite{Su2013}.
Nevertheless, all these papers only address the steady-state response of the closed-loop systems.


The transient performance of the closed-loop system is also important because  physical systems are inevitably subject to transient performance constraints. An effective tool for achieving prescribed performance of the closed-loop system
is the barrier Lyapunov function (BLF) technique. This technique was first used to deal with the stabilization problem  \cite{LiuL2021}, \cite{Ngo2005},  \cite{Tee2011} and was also applied to  the control of robots \cite{Li2024Robots}, and  UAVs \cite{Restrepo2019UAV}, etc. The technique was further used to address the prescribed performance of the output regulation problem for various classes of  nonlinear systems in \cite{Sun2015}, \cite{Sun2020} and \cite{Zhu2023}, and was applied to the control of microelectromechanical devices in \cite{Sun2022}.
Recently, the barrier Lyapunov function technique was further developed to design a distributed control law to deal with the leader-following consensus problem with the prescribed performance  for a class of linear multi-agent systems in \cite{Luo2025}, and the cooperative output regulation for a class of nonlinear multi-agent systems  with prescribed performance was studied in \cite{Yan2025}.
But since \cite{Yan2025} relied on the approximation capability of neural networks, \textcolor{black}{it cannot drive the tracking error to the origin.}

In this article, we will further address  the cooperative output regulation problem with the  prescribed performance for the same class of multi-agent systems studied in  \cite{Dong2014ASME} and  \cite{Su2013}.
Three specific challenges of our problem over the problems in \cite{Dong2014ASME} and  \cite{Su2013} are as follows. First,  we need to make the transient response satisfy the prescribed constraints.
Thus, the approaches of \cite{Dong2014ASME} and  \cite{Su2013} do not apply  to our problem. To deal with the time-varying constraints on the transient response of the output, we need to synthesize a time-varying control law that entails a time-varying
  barrier Lyapunov function for the closed-loop system. As a result, the stability analysis of the closed-loop system is \textcolor{black}{much more complex than the problems} in  \cite{Dong2014ASME} and  \cite{Su2013}.
 Second, the follower graph in \cite{Dong2014ASME} and  \cite{Su2013} is assumed to be undirected, \textcolor{black}{which admits a quadratic Lyapunov function} for the closed-loop system. In contrast, our follower graph is directed, which calls for \textcolor{black}{a more sophisticated Lyapunov function} for the closed-loop system. Third, since the constraints on the virtual outputs may be discontinuous, we cannot apply the Barbalat's lemma as in \cite{Dong2014ASME} and  \cite{Su2013} to conclude the  convergence of the tracking error. Instead, we have to apply the generalized  Barbalat's lemma to conclude the  convergence of the tracking error. As a result, \textcolor{black}{a more advanced convergence analysis} of the closed-loop system is required.  It turns out that, by combining the  barrier Lyapunov function, the distributed internal model, and the generalized Barbalat's lemma, we manage to come up with
  a time-varying distributed  state feedback control law and show that
 \textcolor{black}{the tracking error not only tends to zero asymptotically, but also satisfies} the prescribed constraints for all time as long as
 the initial tracking error satisfies the prescribed constraints.

\color{black}
Three points are worth mentioning.
\textcolor{black}{First, the barrier Lyapunov functions} used in the literature \cite{Sun2015}, \cite{Sun2020}, \cite{Sun2022}, \cite{Zhu2023} \textcolor{black}{for dealing with a single-agent system} are not applicable to multi-agent systems. 
\color{black}
To deal with our problem, we need to devise a novel Lyapunov function based on the BLF technique and distributed internal model principle and make use of the virtual tracking error, \textcolor{black}{ensuring that the control law is distributed. Second,} compared with the result in \cite{Luo2025}, which deals with the leader-following consensus problem for \textcolor{black}{a known linear multi-agent system}, our system is nonlinear with uncertainty and the technique used in our article is \textcolor{black}{much more complex than that} of \cite{Luo2025}. \textcolor{black}{Third, in contrast} to the result in \cite{Yan2025}, where tracking errors are only guaranteed to be \textcolor{black}{uniformly bounded,} our approach achieves exact asymptotic tracking and disturbance rejection.

The rest of the article is organized as follows. Section II provides some preliminaries. Section III provides the main results. An application to the generalized Lorenz system is given in Section IV. Finally, Section V concludes this article.

\emph{Notation}. A continuous function $\alpha : [0,a) \rightarrow [0,\infty)$, $a>0$ is said to be a \textcolor{black}{class $\mathcal{K}$ function, denoted by $\alpha \in \mathcal{K}$, if $\alpha(0)=0$ and $\alpha$ is strictly monotonically increasing.}
Further, if $a = \infty$ and $\lim_{s \rightarrow \infty} \alpha(s) = \infty$, then $\alpha$ is said to be a class $\mathcal{K}_{\infty}$ function, denoted by $\alpha \in \mathcal{K}_{\infty}$ \cite{Khalil2002}.
For any symmetric matrix $A$, $\lambda_{max}(A)$ and $\lambda_{min}(A)$ represent its maximum and minimum eigenvalues, respectively.  Let $t_i \in [0,\infty)$, $i = 0, 1, \cdots$, be a sequence, and $\tau_i = t_{i+1} - t_i$. $\{t_i, i=0, 1,\cdots\}$  is said to admit a dwell time $\tau$ if there exists a $\tau >0$ such that
$\tau_i  \geq \tau$ for all $i$.
A function $f: [0, \infty) \mapsto \mathbb{R}^n$ is said to be piecewise continuous if there exists a sequence
$\{t_i \in [0,\infty), i=0, 1,\cdots\}$, which admits a dwell time,  such that $f$ is continuous on every interval $[t_i, t_{i+1})$.  A function $f: [0, \infty) \mapsto \mathbb{R}^n$ is said to be piecewise differentiable if there exists a sequence
$\{t_i \in [0,\infty), i=0, 1,\cdots\}$, which admits a dwell time,  such that $\dot{f}$ exists  on every interval $[t_i, t_{i+1})$.

\section{Preliminaries and Problem Formulation}
\subsection{Graph Theory}

We introduce some graph notation which can be found in \cite{Su2011}. A graph is defined as $\mathcal{G}=(\mathcal{V}, \mathcal{E})$, where $\mathcal{V}=\{0,1, \ldots, N\}$ is the node set and $\mathcal{E}=\{(i, j): i, j \in \mathcal{V}, i \neq j\} \subseteq \mathcal{V} \times \mathcal{V}$ is the edge set. If an edge $(j, i) \in \mathcal{E}$, then node $j$ is called a neighbor of node $i$.
Let $\mathcal{N}_i = \{j:(j,i) \in \mathcal{E}\}$ denote the neighbor set of the $i$th node.
If $\mathcal{E}$ contains a subset of the form $\left\{\left(i_1, i_2\right),\left(i_2, i_3\right), \ldots,\left(i_k, i_{k+1}\right)\right\}$, this subset is called a path of $\mathcal{G}$ from $i_1$ to $i_{k+1}$, and node $i_{k+1}$ is said to be reachable from node $i_1$.
A node that has no neighbor is called the root. A graph is called a directed tree if in this graph, every node has exactly one neighbor except for the root.

A graph $\mathcal{G}_s=\left(\mathcal{V}_s, \mathcal{E}_s\right)$ is a subgraph of $\mathcal{G}=(\mathcal{V}, \mathcal{E})$ if $\mathcal{V}_s \subseteq \mathcal{V}$ and $\mathcal{E}_s \subseteq \mathcal{E} \cap\left(\mathcal{V}_s \times \mathcal{V}_s\right)$. A subgraph $\mathcal{G}_s$ is called a directed spanning tree of $\mathcal{G}$ if $\mathcal{G}_s$ is a directed tree and $\mathcal{V}_s = \mathcal{V}$. The graph $\mathcal{G}$ is said to contain a directed spanning tree if a directed spanning tree is a subgraph of $\mathcal{G}$.

Define $\mathcal{A}=\left[a_{i j}\right]_{i,j = 0}^{N} \in \mathbb{R}^{(N+1) \times (N+1)}$ as the weighted matrix of a graph $\mathcal{G}$, where $a_{i i}=0$, and $a_{i j}>0$ if and only if $(j, i) \in \mathcal{E}$.
Denote the Laplacian matrix associated with $\mathcal{A}$ as $\mathcal{L} = [h_{ij}]_{i,j = 0}^{N} \in \mathbb{R}^{(N+1) \times (N+1)}$ with $h_{i i}=\sum_{j=0}^N a_{i j}$ and $h_{i j}=-a_{i j}$ if $i \neq j$.


%

\subsection{Problem Description}

Consider the class of uncertain nonlinear multi-agent systems as follows
\begin{subequations}\label{eq.nonlinear_system}
\begin{align}
	\dot{x}_i &= f_i(x_i,y_i,v,w)  \\
	\dot{y}_i &= g_i(x_i,y_i,v,w) + b_i(w) u_i \\
	e_i &= y_i - q(v,w)
\end{align}
\end{subequations}
where $i = 1,2,\cdots,N$, $(x_i,y_i) \in \mathbb{R}^n \times \mathbb{R}$ is the state with $y_i$ being the performance output, $e_i \in \mathbb{R}$ is the error output, $u_i \in \mathbb{R}$ is the control input, $w \in \mathbb{W} \subset \mathbb{R}^{n_w}$ is a constant uncertain parameter vector, and $v \in \mathbb{R}^{n_v}$ represents the time-varying reference and/or disturbance satisfying $v(0) \in \mathbb{V}_0 \subset \mathbb{R}^{n_v}$ with $\mathbb{W}$ and $\mathbb{V}_0$ nonempty and compact. The system nonlinearities $f_i, g_i$ and the output mapping $q$ in \eqref{eq.exosystem-b} are sufficiently smooth and satisfy $f_i(0,0,0,w) = g_i(0,0,0,w) = q(0,w) = 0$, $\forall w \in \mathbb{W}$.
$b_i(w)$ is the uncertain gain which is nonzero and satisfies $\underline{b}_i \le b_i(w) \le \bar{b}_i $. Without loss of generality, we consider the case where $b_i(w) > 0$ and $\underline{b}_i > 0$.

Besides, it is assumed that the reference and/or disturbance $v$ is \textcolor{black}{generated by an exosystem}
\begin{subequations}\label{eq.exosystem}
\begin{align}
	&\textcolor{black}{\dot{v} = A_1 v,~~ v(0) = v_0} \\
	&y_0 = q(v,w) \label{eq.exosystem-b}
\end{align}
\end{subequations}
where $y_0$ is the output of the exosystem, and
$A_1$ is a known constant matrix with all its eigenvalues distinct with zero real parts.
As a result, the general solution of the exosystem \eqref{eq.exosystem} is a combination of the finite sinusoidal functions with the amplitudes and initial phases depending on $v_0$, and there exists a compact set $\mathbb{V} \subseteq \mathbb{R}^{n_v}$ such that $v(t) \in \mathbb{V}$ for all $t \ge 0$.

\textcolor{black}{Systems \eqref{eq.nonlinear_system} and \eqref{eq.exosystem} can be viewed as a multi-agent system with \eqref{eq.exosystem} as the leader system and \eqref{eq.nonlinear_system} as the follower system containing $N$ subsystems. Like in \cite{Su2011}, the communication among these systems is described by 
a graph $\mathcal{G}$ with the node set ${\cal V} = \{0, 1, \cdots, N \}$  where node $0$ denotes the leader system and the other $N$ integers denote the $N$ subsystems of the follower system.}

We state the following assumption and definition:
\begin{assmp}
	The graph $\mathcal{G}$ contains a directed spanning tree with node 0 as its root.
	\label{assmp.graph}
\end{assmp}

\begin{defin}
	\cite{Horn1991} ($\mathcal{M}$-matrix) An $\mathcal{M}$-matrix is a square matrix $S$ satisfying that $S \in \{[s_{ij}]: s_{ij} \le 0, i \neq j\}$ and all its eigenvalues have positive real part.
\end{defin}

\begin{rem}
	Let $H = [h_{ij}]_{i,j = 1}^N \in \mathbb{R}^{N \times N}$.
	From \cite{Su2011}, under Assumption \ref{assmp.graph},  the Laplacian matrix $\mathcal{L}$ can be partitioned as
	$ \mathcal{L} = \begin{bmatrix}
		\begin{array}{c|c}
			0 & 0_{1 \times N}  \\ \hline
			-\Delta & H
		\end{array}
	\end{bmatrix}
	$, where $\Delta = {\rm col}(a_{10}, \cdots, a_{N0})$, and $H$ is an $\mathcal{M}$-matrix.
\end{rem}

To describe our distributed control law, like in \cite{Dong2014ASME}, for $i=1,\cdots,N$,
let
\begin{equation}
	\begin{aligned}
		e_{vi} =& \sum_{j=1}^{N} h_{ij} e_j  = \sum_{j=1}^{N} a_{i j} (e_i - e_j) + a_{i 0} e_i  \\
		= &\sum_{j=1}^{N} a_{i j} (y_i - y_j) + a_{i 0} (y_i - y_0),
	\end{aligned}
\end{equation}
which is called virtual output error. Also, let $e_v =  {\rm col}(e_{v1}, \cdots, e_{vN})$. Then
	\begin{equation}
	e_v =  H e.
\label{eq.evHe}
\end{equation}
In terms of the virtual output error, the distributed control law can be described as follows:
\color{black}
\begin{subequations}\label{eq.dynamic_controller}
\begin{align}
	u_i &= \kappa_{1i} (\eta_i,e_{vi}, k_{bi}(t)) \\
	\dot{\eta}_i &= \kappa_{2i} (\eta_i,e_{vi}, k_{bi}(t))
\end{align}
\end{subequations}
\color{black}
where $\eta_i \in \mathbb{R}^{n_{\eta_i}}$ with $n_{\eta_i}$ to be specified later, $k_{bi}(t)$ is the performance constraint function to be characterized later, and all functions in \eqref{eq.dynamic_controller} are \textcolor{black}{defined and sufficiently smooth on the prescribed performance domain}.
Such a control law is called a distributed control because the control of each subsystem \textcolor{black}{only relies on the measurement outputs} of itself and its neighbors. Under the control law \eqref{eq.dynamic_controller}, \textcolor{black}{denote the state of the closed-loop system by} $x_{ci} = {\rm col}(x_i, \eta_i)$.
Then, we describe the cooperative output regulation problem with constraint on the error output $e$ as follows:

\begin{pro} \label{pro.1}
	Given the multi-agent system \eqref{eq.nonlinear_system}, the exosystem \eqref{eq.exosystem},
	the digraph $\mathcal{G}$,
	two known nonempty sets $\mathbb{V}_0$, $\mathbb{W}$ \textcolor{black}{containing the respective origins},  and a set of constraint functions $k_{ci}(t)$, $i = 1, \cdots, N$, find a distributed control law of the form \eqref{eq.dynamic_controller} such that,
	for all $v(0) \in \mathbb{V}_0$,  $w \in \mathbb{W}$, and any initial states $(x_{ci}(0), y_i(0)) $ satisfying $|e_i(0)| < k_{ci}(0)$,  $i=1, \cdots, N$,   the closed-loop system  satisfies the following three properties:
	
	\textcolor{black}{(i) The trajectories are bounded}  over $t > 0$.
	
	(ii) The trajectories  satisfy $\lim_{t \rightarrow \infty} e_i(t) = 0$.
	
	(iii) The trajectories satisfy $|e_i(t)| < k_{ci}(t)$ for all $t > 0$.
\end{pro}

\begin{rem}
	
	Different from the  cooperative robust output regulation problem studied in, for example,  \cite{Dong2014ASME}, \cite{Su2011}, \cite{Su2013}, there is an additional property (iii) in  Problem \ref{pro.1}. \textcolor{black}{By imposing this property}, the tracking errors $e_i(t)$ will be constrained within a prescribed performance set. As a result, \textcolor{black}{the transient response performance of the output regulation is guaranteed.}
\end{rem}

\subsection{Preliminaries for Cooperative Output Regulation}

Based on the framework for handling the output regulation problem for a general nonlinear system  given in \cite{Huang2004general}, we address our problem  in two steps. In the first step, we define an appropriate dynamic compensator called internal model.
The attachment of the internal model to the given plant leads to an augmented system. The internal model has the property that the stabilization solution of the augmented system will lead to the output regulation solution of the given plant and exosystem.
In the second step, we further design a robust controller to stabilize this augmented system.
\textcolor{black}{In this subsection, we will accomplish the first step.}

We begin by giving two standard assumptions.
\begin{assmp}
	For all $i = 1, \cdots, N$, there exist globally defined smooth functions $\mathbf{x}_i: \mathbb{R}^{n_v} \times \mathbb{R}^{n_w}  \rightarrow \mathbb{R}^n$ with $\mathbf{x}_i (0,0) = 0$ such that
	\begin{equation}
		\frac{\partial \mathbf{x}_i (v,w)}{\partial v} A_1 v = f_i(\mathbf{x}_i (v,w), q(v,w), v, w)
	\end{equation}
	for all $(v,w) \in \mathbb{R}^{n_v} \times \mathbb{W}$.
	\label{assmp.regular_equation}
\end{assmp}
Under Assumption \ref{assmp.regular_equation}, let $\mathbf{y}_i (v,w) = q(v,w)$ and
\begin{equation}
\begin{aligned}
	&\mathbf{u}_i (v,w) \\
	&= b_i^{-1}(w) [\mathcal{L}_{A_1 v} q(v,w) -g_i(\mathbf{x}_i (v,w), q(v,w), v, w)]
\end{aligned}
\end{equation}
with $\mathcal{L}_{A_1 v} q(v,w) = \left(\partial q(v,w)/\partial v\right) A_1 v$. Then, according to \cite{Huang2004general}, $\{\mathbf{x}_i (v,w), \mathbf{y}_i (v,w), \mathbf{u}_i (v,w)\}$ is the solution of the regulator equations associated with \eqref{eq.nonlinear_system} and \eqref{eq.exosystem}, and the solvability of the regulator equations is a necessary condition for the solvability of the output regulation problem.

\begin{assmp}
	The functions $\mathbf{u}_i (v,w)$ are polynomials in $v$ with coefficients depending on $w$.
	\label{assmp.u}
\end{assmp}
	
\begin{rem} \label{rem.internal_model}
	Under Assumption \ref{assmp.u}, for $i=1,2, \cdots, N$, there exist  integers $r_i$ such that $\mathbf{u}_i(v,w)$ satisfy, for all trajectories $v(t)$ of the exosystem and all $w \in \mathbb{W}$,
	
	\begin{equation}
		\begin{aligned}
			\frac{d^{r_i} \mathbf{u}_i (v,w)}{d t^{r_i}} =& a_{1i} \mathbf{u}_i (v,w) + a_{2i} \frac{d \mathbf{u}_i (v,w)}{d t}  \\
			& + \cdots + a_{r_i i} \frac{d^{r_i-1}  \mathbf{u}_i(v,w)}{d t^{r_i-1}}
		\end{aligned}
	\end{equation}
    
	where $a_{1i}, a_{2i}, \cdots, a_{r_i i}$ are real scalars such that all the roots of the polynomials
	\begin{equation}
		\varphi_i ( \lambda ) =  \lambda^{r_i} - a_{1i} - a_{2i} \lambda -  \cdots  - a_{r_i i} \lambda^{r_i-1}
		\label{eq.polynominal}
	\end{equation}
	are distinct with zero real part \cite{Huang2004}.
\end{rem}
	
	Let $\tau_i (v,w) = {\rm col}(\mathbf{u}_i, \mathcal{L}_{A_1 v} \mathbf{u}_i, \cdots, \mathcal{L}_{A_1 v}^{r_i-1} \mathbf{u}_i  )$ and
	\begin{subequations}
	\begin{align}
		\Phi_i &=
		\left[
		\begin{array}{c|c}
			0 & I_{r_i-1}  \\ \hline
			a_{1i} & a_{2i}, \cdots, a_{r_i i}
		\end{array} \right] \\
		\Gamma_i &=
		\left[
		\begin{array}{cccc}
			1 & 0 & \cdots & 0
		\end{array}
		\right]
		_{1 \times r_i}.
	\end{align}
	\end{subequations}
	Then $\tau_i(v,w)$ satisfy
	\begin{subequations}\label{eq.generator}
	\begin{align}
		\frac{\partial \tau_i(v,w)}{\partial v} A_1 v &= \Phi_i \tau_i(v,w) \\
		\mathbf{u}_i(v,w) & = \Gamma_i \tau_i(v,w).
	\end{align}
	\end{subequations}
	System \eqref{eq.generator} is used to generate the steady-state input $\mathbf{u}_i (v,w)$, and thus called a steady-state generator with output $\mathbf{u}_i$. Since $(\Gamma_i, \Phi_i )$ is observable and the eigenvalues of $\Phi_i$ have zero real parts, by \cite{Nikiforov1998} and Proposition A.2 of \cite{Huang2004}, for any controllable pair $(M_i,N_i)$ with $M_i \in \mathbb{R}^{r_i \times r_i}$ Hurwitz and $N_i \in \mathbb{R}^{r_i \times 1}$\textcolor{black}{, each of the following Sylvester equations}
	\begin{equation}
		T_i \Phi_i  - M_i T_i = N_i \Gamma_i
		\label{eq.sylvester}
	\end{equation}
	admits a unique solution $T_i \in \mathbb{R}^{r_i \times r_i}$ which is nonsingular.
	
	Let $\Psi_i = \Gamma_i T_i^{-1} \in \mathbb{R}^{1 \times r_i}$ and $\theta_i(v,w) = T_i \tau_i(v,w)$. Then the steady-state generator becomes
	\begin{subequations}
	\begin{align}
		& \dot{\theta}_i = (M_i + N_i \Psi_i ) \theta_i  \\
		& \mathbf{u}_i(v,w) = \Psi_i   \theta_i.
	\end{align}
	\end{subequations}
Define a dynamic compensator  as follows
	\begin{equation}
		\dot{\eta}_i = M_i \eta_i + N_i u_i
		\label{eq.internal_model}
	\end{equation}
	where $\eta_i \in \mathbb{R}^{r_i \times 1}$. The dynamic compensator \eqref{eq.internal_model} is called the internal model of \eqref{eq.nonlinear_system} and \eqref{eq.exosystem}.

Attaching the internal model \eqref{eq.internal_model} to \eqref{eq.nonlinear_system} and performing the following coordinate and input transformation
\begin{subequations}\label{eq.coordinate_transformation}
\begin{align}
	\bar{x}_i & = x_i - \mathbf{x}_i(v,w)  \\
	\tilde{\eta}_i & = \eta_i - \theta_i(v,w) - N_i b_i^{-1}(w) e_i  \\
	e_i & = y_i - q(v,w)  \\
	\bar{u}_i & = u_i - \Psi_i  \eta_i   \label{eq.coordinate_transformation-c}
\end{align}
\end{subequations}
yields the following system:
\begin{subequations}\label{eq.augment_system}
\begin{align}
	\dot{\bar{x}}_i &= \bar{f}_i(\bar{x}_i, e_i, \mu)  \label{eq.augment_system-a}\\
	\dot{\tilde{\eta}}_i &= M_i \tilde{\eta}_i + M_i N_i b_i^{-1}(\mu) e_i - N_i b_i^{-1}(\mu) \bar{g}_i(\bar{x}_i, e_i, \mu)  \\
	\dot{e}_i &= \bar{g}_i(\bar{x}_i, e_i, \mu) + b_i(\mu) \Psi_i \tilde{\eta}_i + \Psi_i N_i e_i + b_i(\mu) \bar{u}_i
\end{align}
\end{subequations}
where $\mu = (v,w)$ and
\begin{subequations}
\begin{align}
	\bar{f}_i(\bar{x}_i, e_i, \mu) =& f_i(\bar{x}_i + \mathbf{x}_i(v,w), e_i + q(v,w), v, w) \nonumber\\
	& - f_i(\mathbf{x}_i(v,w), q(v,w), v, w)  \\
	\bar{g}_i(\bar{x}_i, e_i, \mu) =& g_i(\bar{x}_i + \mathbf{x}_i(v,w), e_i + q(v,w), v, w) \nonumber\\
	& - g_i(\mathbf{x}_i(v,w), q(v,w), v, w).
\end{align}
\end{subequations}
Let $\Sigma = \mathbb{V} \times \mathbb{W}$. It can be verified that for $i = 1,2,\cdots,N$, and any $\mu \in \Sigma $,
\begin{subequations}
\begin{align}
	\bar{f}_i(0,0,\mu) &= 0 \\
	\bar{g}_i(0,0,\mu) &= 0.
\end{align}
\end{subequations}
Let $z_i = {\rm col}(\bar{x}_i, \tilde{\eta}_i)$ and
\begin{equation}
\begin{aligned}
	&F_i(z_i, e_i, \mu) =  \\
	&\begin{bmatrix}
		& \bar{f}_i(\bar{x}_i, e_i, \mu)  \\
		& M_i \tilde{\eta}_i + M_i N_i b_i^{-1}(\mu) e_i - N_i b_i^{-1}(\mu) \bar{g}_i(\bar{x}_i, e_i, \mu)
	\end{bmatrix}.
\end{aligned}
\end{equation}
Then, the new system \eqref{eq.augment_system} has the following form
\begin{subequations}\label{eq.augment_system2}
\begin{align}
	\dot{z}_i &= F_i(z_i, e_i, \mu)  \label{eq.augment_system2-a}\\
	\dot{e}_i &= \bar{g}_i(\bar{x}_i, e_i, \mu) + b_i(\mu) \Psi_i \tilde{\eta}_i + \Psi_i N_i e_i + b_i(\mu) \bar{u}_i .
\end{align}
\end{subequations}

System \eqref{eq.augment_system2} is called the augmented error system \textcolor{black}{with $\mu(t)$ viewed as the unknown time-varying disturbance.}
Based on the general framework in \cite{Huang2004general}, we only need to focus on stabilizing \eqref{eq.augment_system2} while shaping the transient response of $e_i$.


\subsection{Preliminaries of the Barrier Lyapunov function}\label{subsec.blf}
Compared with the control of a single-agent system, a specific challenge of our problem  is that we cannot design an arbitrary control law but a distributed control law of the form \eqref{eq.dynamic_controller}.
For each $i$, $u_i$ can only rely on $e_{vi}$ instead of $e_i$. Thus, we need to convert our constraints on $e_i$ to the constraints on $e_{vi}$.



Motivated by \cite{Luo2025}, we can process the conversion as follows. Since  $e_v = H e$ and $H$ is nonsingular, we have $e = H^{-1} e_v$. Denote $H^{-1} = {[ \bar{h}_{ij} ]}_{i,j = 1}^{N} $ and $\bar{h}_i = \sum_{j=1}^{N} |\bar{h}_{ij}|$. For all $j \in \{1, \cdots, N\}$, let
\begin{equation}
\begin{aligned}
	\mathbb{I}_j &= \{i | i \in \{1, \cdots, N\}, \bar{h}_{ij} \neq 0\}
\end{aligned}
\end{equation}
and
\begin{equation}
	k_{bj}(t) = \min_{i \in \mathbb{I}_j} \left\{ \frac{k_{ci}(t)}{\bar{h}_i} \right\}.
	\label{eq.kbi}
\end{equation}
According to (8)-(13) in \cite{Luo2025}, if the virtual output error $e_{vi}(t)$ satisfies
\begin{equation}
	\|e_{vi} (t)\| < k_{bi}(t), \ \forall t \ge 0, \ i=1,\cdots,N,
	\label{eq.constraint_ev}
\end{equation}
then, the performance constraint $\|e_i(t)\| < k_{ci}(t)$ can be guaranteed for all $t \ge 0$ and $i=1,\cdots,N$.


Next, we give the following assumption:
\begin{assmp} \label{assmp.kbi_dot}
	(i) For all $i = 1, \cdots, N$, $k_{ci}(t)$ are piecewise differentiable with $\dot{k}_{ci} (t) \le 0$, and have positive upper and lower bounds over $[0, \infty)$. \\
	(ii) $k_{ci}(t)$ are such that $k_{bi}(t)$ are piecewise continuous, satisfying $\dot{k}_{bi}(t) \le 0$, $\underline{\epsilon}_b \le k_{bi}(t) \le \bar{\epsilon}_b$, $\forall t \ge 0$, for some $\bar{\epsilon}_b , ~\underline{\epsilon}_b > 0$, and $k_{bi}(t_d^-) \le k_{bi}(t_d^+)$ at each discontinuous point $t_d$. \\
	(iii) There exists a sequence  $\{t_j \in  [0, \infty), j=0, 1,\cdots\}$ of at most countable points, which admits a dwell time, such that, for all $i = 1, \cdots, N$,   $k_{bi}$ are continuously differentiable on each interval $[t_j, t_{j+1})$, and
	\begin{equation*}
		\sup_{t_j\leq t \leq t_{j+1}, j \in \mathbb{N}} -\dot{k}_{bi} \mbox{ is finite}.
	\end{equation*}
\end{assmp}

%

\begin{rem}	\label{rem.kbi_dot}
	Parts (ii) and (iii) are necessary because they are not implied by Part (i) of the assumption.
	\color{black}
	For example, consider
	\begin{subequations}
		\begin{align}
			& k_{c1}(t) = \begin{array}{ll}
				\text{e}^{- t} + \frac{s}{s+1}, & s \le t < s+1, s \in \mathbb{N}
			\end{array} \\
			& k_{c2}(t) \nonumber\\
			&=  \left\{ \begin{array}{ll}
				\text{e}^{-t} + \frac{3}{5}, & 0 \le t < 2 \\
				\text{e}^{- t} + \frac{s+ \frac{1}{2}}{s+ \frac{3}{2}}, & s + \frac{1}{s} \le t < (s+1) + \frac{1}{s+1}, s \in \mathbb{N}^+.
			\end{array}
			\right.
		\end{align}
	\end{subequations}
	It can be verified that the discontinuous points of $k_{c1}(t)$ are $t = 1, 2, 3, \cdots$, which admits a dwell time $\tau = 1$. Also, the discontinuous points of $k_{c2}(t)$ are $t = 2 + \frac{1}{2}, 3 + \frac{1}{3}, \cdots, s + \frac{1}{s}, \cdots$, and the dwell time is $\tau = \frac{1}{2}$ because $\inf_{s \in \mathbb{N}^+} s + 1 +\frac{1}{s+1} - (s + \frac{1}{s}) = \frac{1}{2}$. Thus, $k_{c1}(t)$ and $k_{c2}(t)$ are piecewise continuous so that Part (i) of Assumption \ref{assmp.kbi_dot} is satisfied. Next, let $k_{b1}(t) = \min(k_{c1}(t), k_{c2}(t))$. Then the discontinuous points of $k_{b1}(t)$ are $1, 2, 2+ \frac{1}{2}, 3, 3 + \frac{1}{3}, \cdots, s, s+ \frac{1}{s}, \cdots, s \in \mathbb{N}^+ $. Since $\lim_{s \rightarrow \infty} s + \frac{1}{s} - s = 0$, the dwell time does not exist. Thus, $k_{b1}(t)$ is not piecewise continuous. Part (ii) of Assumption \ref{assmp.kbi_dot} is violated.
	\color{black}
	
As another example, consider
\color{black}
\begin{subequations}
	\begin{align}
		& k_{c1}(t) = \left\{ \begin{array}{lc}
			1 + \sqrt{1-t}, & 0 \le t < 1 \\
			1, & t \geq 1
		\end{array}
		\right.  \\
		& k_{c2}(t) = 1.5
	\end{align}
\end{subequations}
\color{black}
and $k_{b1}(t) = \min(k_{c1}(t), k_{c2}(t))$. It can be verified that  $k_{c1}(t) $ and $k_{c2}(t)$ satisfy Part (i) of Assumption \ref{assmp.kbi_dot}, but $\dot{k}_{b1}(t) = - \frac{1}{2\sqrt{1-t}}, \forall t \in [\frac{3}{4},1)$. When $t \rightarrow 1$, $\dot{k}_{b1}(t)$ tends to negative infinity. Part (iii) of Assumption \ref{assmp.kbi_dot} is thus violated.
\end{rem}

%
%


\begin{rem}
	Though  Part (i) of Assumption \ref{assmp.kbi_dot} does not guarantee the satisfaction of  Part (ii) and Part (iii) of Assumption \ref{assmp.kbi_dot},
	 for most types of functions  satisfying Part (i) of Assumption \ref{assmp.kbi_dot}, such as piecewise linear functions, exponential functions, or inverse tangent functions,
	  ${{k}}_{bi}(t)$  and  ${\dot{k}}_{bi}(t)$ are discontinuous at no more than finitely many points and thus satisfy Part (ii) and Part (iii) of Assumption \ref{assmp.kbi_dot}.
	 	An example of inverse tangent functions is proved as follows.
\end{rem}

\begin{prop}\label{prop.1}
Let $f_i(t) = a_i - b_i \arctan(c_i t)$ with $a_i, b_i,  c_i > 0$ and $a_i > b_i \frac{\pi}{2} $,  $i = 1, \cdots, N$, and $\phi (t)   = \min_{i = 1, \cdots, N} \{ f_i (t) \}$. Then, both $\phi$  and  $\dot{\phi}$ are discontinuous at no more than finitely many points over  $[0, \infty)$.
\end{prop}

\begin{proof}
	First note that $f_i (t)$ satisfies  Part (i) of Assumption \ref{assmp.kbi_dot}. Now assume $N = 2$. If $f_1 (t) = f_2 (t)$ for all $ t \geq 0$, then $\phi (t) = f_1 (t) = f_2 (t)$ for all $ t \geq 0$. Thus, $\phi$  and $\dot{\phi} (t)$ are continuous.
	Next we assume $f_1 (t) \neq f_2 (t)$.
	If $b_1=b_2$ and $c_1=c_2$, then $f_1(t)-f_2(t)=a_1-a_2\ne0$ for all $t\ge0$, so the two functions do not intersect. In the remaining case, $(b_1,c_1)\ne(b_2,c_2)$.
	We claim  $f_1(t)$ and $f_2(t)$ intersect at no more than two  points over $[0, \infty)$. Otherwise,
	suppose  $f_1(t)$ and $f_2(t)$ intersect at three or more distinct points over $[0, \infty)$.  Then, by the Rolle's Theorem \cite{Binmore1982},  $\dot{f}_1 (t) = \dot{f}_2 (t)$ has at least two solutions over $[0, \infty)$. From
	\begin{subequations}\label{eq.f1'}
		\begin{align}
			\dot{f}_1 (t) &= -b_1 \frac{c_1}{1 + c_1^2 t^2}  \\
			\dot{f}_2 (t) &= -b_2 \frac{c_2}{1 + c_2^2 t^2},
		\end{align}
	\end{subequations}
we obtain
	\begin{equation}
		(b_1 c_1 c_2^2 - b_2 c_2 c_1^2) t^2 = b_2 c_2 - b_1 c_1
	\end{equation}
	which has at most one solution in $[0, \infty)$, leading to a contradiction.  As a result, both $\phi$  and  $\dot{\phi}$ are discontinuous  at no more than two points. Since $\dot{\phi}$ is finite on any such interval $[s_1, s_2)$
	where $0\leq s_1 < s_2 \leq \infty$, Parts (ii) and (iii) of Assumption \ref{assmp.kbi_dot} are satisfied.

	By induction, it can be shown that, for $N \geq 2$, unless $f_1 = f_2 = \cdots = f_N$ which obviously implies Assumption \ref{assmp.kbi_dot} is satisfied,
	both $\phi$  and  $\dot{\phi}$ are discontinuous at no more than finitely many points over  $[0, \infty)$. Thus, $\phi$ is piecewise continuous. Part (ii) of Assumption \ref{assmp.kbi_dot} is satisfied.
	Since $\dot{\phi}$ is finite on any such interval $[s_1, s_2)$
	where $0\leq s_1 < s_2 \leq \infty$, Part (iii) of Assumption \ref{assmp.kbi_dot} is also satisfied.
\end{proof}


\color{black}
Besides, Assumption \ref{assmp.kbi_dot} is the abstraction and generalization of several performance functions commonly used in the literature,
such as constants \cite{Tee2011}, exponential functions \cite{Luo2025}, \cite{Sun2015}, finite-time performance functions \cite{liu2018finitetime}, prescribed-time performance functions \cite{Yan2025}, and trigonometric functions \cite{tan2022trigonometric}.
\color{black}

The following lemma is adapted from Lemma 1 of  \cite{Tee2011a}, \cite{Tee2011}.

\begin{lem}\label{lem.blf}
Let $\mathcal{Z}_i := \{\xi_i \in \mathbb{R}: |\xi_i| < 1\}$,
$i = 1,\cdots,N$.
Also, let $\mathcal{Z} := \mathcal{Z}_1 \times \cdots \times \mathcal{Z}_N$
and $\mathcal{N} := \mathbb{R}^l \times \mathcal{Z}$.
Consider the system
\begin{equation}
    \dot{s} = h(t,s)
    \label{eq.s}
\end{equation}
\textcolor{black}{where
$s := {\rm col}(r,\xi_1,\cdots,\xi_N) \in \mathcal{N}$, and $h: \mathcal{R}_+ \times \mathcal{N} \rightarrow \mathbb{R}^{l+N}$ is piecewise continuous in $t$ and locally Lipschitz in $s$,
uniformly for $t \in \mathcal{R}_+$.
Suppose that there exist continuously differentiable function
$U: \mathbb{R}^{l} \rightarrow \mathbb{R}_{+}$ and
functions $V_i: \mathcal{Z}_i \times \mathcal{R}_+ \rightarrow \mathbb{R}_{+}$ which are continuous in $s$ and piecewise continuous in $t$, $i = 1,\cdots,N$, with
$U$ and each $V_i$ positive definite such that}
\begin{subequations}\label{eq.U_Ws}
    \begin{align}
        & \underline{U}(\|r\|) \le U(r) \le \bar{U}(\|r\|)
        \label{eq.U_Ws-a}\\
        & \underline{V}_i(\xi_i) \le V_i(\xi_i,t) \le \bar{V}_i(\xi_i)
        \label{eq.U_Ws-b}\\
        & \textcolor{black}{\underline{V}_i(\xi_i) \rightarrow \infty
          \text{ as } |\xi_i| \rightarrow 1,}
        \label{eq.U_Ws-c}\\
        & i = 1,\cdots,N, \nonumber
    \end{align}
\end{subequations}
where $\underline{U}$ and $\bar{U}$ are class $\mathcal{K}_{\infty}$
functions, and $\underline{V}_i$ and $\bar{V}_i$ are positive definite functions.
Moreover, let
\begin{equation}
    W(s,t) := U(r) + \sum_{i=1}^{N} V_i(\xi_i,t).
    \label{eq.W_BLF}
\end{equation}
\textcolor{black}{Suppose, for any $\xi_i (t) \in \mathcal{Z}_i, \ i = 1, \cdots, N$,}
\begin{equation}
    \dot{W}(s(t),t) \le 0.
    \label{eq.W_dot_BLF}
\end{equation}
Then, for any initial state $\textcolor{black}{s(0)} \in \mathcal{N}$,
the solution of \eqref{eq.s} exists and satisfies
$\xi_i(t) \in \mathcal{Z}_i$ for all \textcolor{black}{$t \geq 0$} and $i = 1,\cdots,N$.
\end{lem}

\begin{rem}
This lemma is a combination of Lemma 1 in \cite{Tee2011a} and
Lemma 1 in \cite{Tee2011}.
The latter considers a single constrained scalar variable, whereas
our result considers $N>1$ constrained variables.
Although the former deals with multiple constrained variables,
it employs time-invariant constraint functions.
By contrast, our result allows constraint functions to vary with time.
\end{rem}

\section{Main Results}

In this section, we will address the cooperative output regulation problem with constraints on the output error $e_i(t)$. For convenience,  put system \eqref{eq.augment_system2} to the following form
\begin{subequations}\label{eq.augment_system3}
	\begin{align}
		\dot{z}_i &= F_i(z_i, e_i, \mu)  \label{eq.augment_system3-a}\\
		\dot{e}_i &= G_i(z_i, e_i, \mu) + b_i(\mu) (u_i - \Psi_i \eta_i) \label{eq.augment_system3-b}
	\end{align}
\end{subequations}
where $G_i(z_i, e_i, \mu) = \bar{g}_i(\bar{x}_i, e_i, \mu) + b_i(\mu) \Psi_i  \tilde{\eta}_i + \Psi_i N_i e_i$, which  satisfies $G_i(0, 0, \mu) = 0$.

Before giving the next theorem, \textcolor{black}{we need to present a property of} $G_i(z_i,e_i,\mu)$. Let $\Sigma = \mathbb{V} \times \mathbb{W}$. Since $G_i(0,0,\mu) = 0$ for all $\mu \in \Sigma$, from Lemma 7.8 in \cite{Huang2004}, there exists a positive constant $c_0$ depending on $\Sigma$ and some known smooth functions $\pi_i(\cdot) \ge 1$ and $\phi_i(\cdot) \ge 1$ such that for all $\mu \in \Sigma$
\begin{equation}
	\| G_i(z_i,e_i,\mu) \|^2 \le c_0 (\pi_i(z_i) \|z_i\|^2 + \phi_i(e_i)e_i^2).
	\label{eq.functions_le1}
\end{equation}
As a result, for all $\mu \in \Sigma$,
\begin{equation}
	\| G(z,e,\mu) \|^2 \le c_0 (\sum_{i=1}^{N} \pi_i(z_i) \|z_i\|^2 + \sum_{i=1}^{N} \phi_i(e_i)e_i^2)
	\label{eq.functions_le2}
\end{equation}
where $G(z,e,\mu) = {\rm col}(G_1(z_1,e_1,\mu), \cdots, G_N(z_N,e_N,\mu))$.

Also, we need the following assumption:
\begin{assmp}
	For $i = 1, \cdots, N$, there exist $C^1$ functions, i.e., continuously differentiable functions, $U_{0i}(\cdot)$  such that $U_{0i}(\bar{x}_i)$ and the derivative of $U_{0i}(\bar{x}_i)$ along the solutions of  \eqref{eq.augment_system-a} satisfy
	
	\begin{subequations}
		\begin{align}
			& \underline{\alpha}_{0i} (\| \bar{x}_i \|) \le U_{0i}(\bar{x}_i) \le \bar{\alpha}_{0i} (\| \bar{x}_i \|) \\
			& \dot{U}_{0i} (\bar{x}_i) \le -\alpha_{0i} (\| \bar{x}_i \|) + \delta_i \gamma_{0i} ( e_i )
		\end{align}
	\end{subequations}
	where $\delta_i$ are some known positive constants, $\alpha_{0i}$, $\underline{\alpha}_{0i}$, and $\bar{\alpha}_{0i}$ are some known class $\mathcal{K}_{\infty}$ functions satisfying
	\begin{equation}
		\begin{aligned}
			\limsup_{s \rightarrow 0^+} \frac{\alpha_{0i}^{-1}(s^2)}{s} < \infty
		\end{aligned}
	\end{equation}
	and $\gamma_{0i} (\cdot)$ are some known smooth positive definite functions.
	\label{assmp.ISS_Lyapunov}
\end{assmp}

\begin{rem}\label{rem.ISS}
	Assumption \ref{assmp.ISS_Lyapunov} guarantees that,  for $i = 1,\cdots, N$,  each subsystem $\dot{\bar{x}}_i = \bar{f}_i(\bar{x}_i, e_i, \mu)$ is input-to-state stable (ISS) with respect to the state $\bar{x}_i$ and the input $e_i$. Furthermore, by Lemma 3.1 in \cite{Xu2010}, there exist $C^1$ functions $U_{1i}(z_i)$ for the subsystem \eqref{eq.augment_system2-a} satisfying, for all $\mu \in \Sigma$,
	\begin{subequations}\label{eq.V1}
	\begin{align}
		& \underline{\alpha}_{1i} (\| z_i \|) \le U_{1i}(z_i) \le \bar{\alpha}_{1i} (\| z_i \|) \\
		& \dot{U}_{1i} (z_i) \le - \| z_i \|^2 + \bar{\delta}_i \bar{\varkappa}_i (e_i)
	\end{align}
	\end{subequations}
	where $\underline{\alpha}_{1i}$ and $\bar{\alpha}_{1i}$ are class $\mathcal{K}_{\infty}$ functions, $\bar{\delta}_i$ are some known positive constants, and $\bar{\varkappa}_i (\cdot)$ are some known smooth positive definite functions.
\end{rem}

From \eqref{eq.V1}, by using the changing supply function technique \cite{Sontag1995}, we obtain that, for all $i=1,\cdots,N$, given any smooth functions $\Theta_i(z_i) > 0$, there exist $C^1$ functions $U_{2i}(\cdot)$ such that, for all $\mu \in \Sigma$, $U_{2i}(z_i)$ and the derivatives of $U_{2i}(z_i)$ along the trajectories of $z_i$-subsystem \eqref{eq.augment_system2-a} satisfy
\begin{subequations}
	\begin{align}
		& \underline{\alpha}_{2i} (\| z_i \|) \le U_{2i}(z_i) \le \bar{\alpha}_{2i} (\| z_i \|) \\
		& \dot{U}_{2i} (z_i) \le - \Theta_i(z_i) \| z_i \|^2 + \hat{\delta}_i \hat{\varkappa}_i (e_i) e_i^2
	\end{align}
	\label{eq.V2i}
\end{subequations}
where $\underline{\alpha}_{2i}$ and $\bar{\alpha}_{2i}$ are class $\mathcal{K}_{\infty}$ functions, $\hat{\delta}_i$ are known positive constants, and $\hat{\varkappa}_i$ are some known smooth functions satisfying $\hat{\varkappa}_i(\cdot) \ge 1$. Let $U (z) = \sum_{i=1}^{N} U_{2i}(z_i)$. Then, for all  $\mu \in \Sigma$, along the trajectory of the $z$-subsystem, we have
\begin{subequations}\label{eq.V2}
	\begin{align}
		& \underline{\alpha} (\| z \|) \le U (z) \le \bar{\alpha} (\| z \|) \label{eq.V2-a}\\
		& \dot{U} (z) \le - \sum_{i=1}^{N} \Theta_i(z_i) \| z_i \|^2 + \hat{\delta} \sum_{i=1}^{N} \hat{\varkappa}_i (e_i) e_i^2 \label{eq.V2-b}
	\end{align}
\end{subequations}
where $\underline{\alpha}$ and $\bar{\alpha}$ are some class $\mathcal{K}_{\infty}$ functions, and $\hat{\delta} = \max_{i=1,\cdots,N} \{\hat{\delta}_i\}$ is known.

Next, for all $i = 1, \cdots, N$, consider the following distributed controller
\begin{subequations}\label{eq.controller}
	\begin{align}
		u_i &= - c_i \frac{\gamma_i(e_{vi}^2, k_{bi})}{k_{bi}^2 - e_{vi}^2} e_{vi} + \Psi_i \eta_i  \\
		\dot{\eta}_i &= M_i \eta_i + N_i u_i
	\end{align}
\end{subequations}
where $c_i$ are to be determined by \eqref{eq.ci},
and $\gamma_i(e_{vi}^2, k_{bi}(t))$ are positive functions defined  as
\begin{equation}
\begin{aligned}
	& \gamma_i(e_{vi}^2, k_{bi}(t) ) = k_i \rho_i(e_{vi}) (k_{bi}^2(t) - e_{vi}^2) + \frac{ k_{bi}^4(t) }{k_{bi}^2(t) - e_{vi}^2}.
\end{aligned}
\label{eq.gamma}
\end{equation}
with constants $k_i > 0$ and smooth positive even functions $\rho_i(\cdot)$, non-decreasing on $[0, \infty)$, for which a sufficient condition is given by \eqref{eq.k^*}.

To make performance constraints \eqref{eq.constraint_ev} satisfied, let $\xi_i = \frac{e_{vi}}{k_{bi}}$. Then,  we introduce the following barrier Lyapunov functions:
\begin{equation}
	\begin{aligned}
		& V_{bi}(\xi_i) = \log \frac{1}{1 - \xi_i^2} = \log \frac{k_{bi}^2}{k_{bi}^2 - e_{vi}^2}, \\
		& i = 1,\cdots, N.
	\end{aligned}
	\label{eq.Vbi}
\end{equation}
From \eqref{eq.Vbi}, we have $e_{vi}^2 = k_{bi}^2(1 - \text{e}^{-V_{bi}})$. In order to facilitate the subsequent derivation,  denote
\begin{equation}
	\begin{aligned}
		\bar{\gamma}_i(V_{bi},k_{bi} ) &= \gamma_i(e_{vi}^2,k_{bi} )  \\
		&= \gamma_i(k_{bi}^2(1 - \text{e}^{-V_{bi}}),k_{bi} ), \ i = 1,\cdots, N.
	\end{aligned}
	\label{eq.gamma_bar}
\end{equation}

\begin{lem}\label{lem.gamma_bar}
	Under Assumption \ref{assmp.kbi_dot}, $\bar{\gamma}_i(V_{bi},k_{bi} )$ given by \eqref{eq.gamma_bar} satisfy the following inequalities
	\begin{equation}
	\begin{aligned}
		& \int_{0}^{V_{bi}} \frac{\partial \bar{\gamma}_i(s, k_{bi} ) }{\partial k_{bi}} \dot{k}_{bi} ds \le 0  .
	\end{aligned}
		\label{eq.gamma_dot3}
	\end{equation}
\end{lem}

\begin{proof}
	From \eqref{eq.Vbi}, we obtain
	\begin{subequations}\label{eq.e^Vbi}
		\begin{align}
			(k_{bi}^2 - e_{vi}^2) &= k_{bi}^2 \text{e}^{- V_{bi}}  \\
			\text{e}^{V_{bi}} &= \frac{ k_{bi}^2 }{k_{bi}^2 - e_{vi}^2}.
		\end{align}
	\end{subequations}
	Further, from \eqref{eq.gamma_bar}, \eqref{eq.gamma} and \eqref{eq.e^Vbi}, we have
	\begin{equation}
		\begin{aligned}
			\bar{\gamma}_i (V_{bi}, k_{bi} ) &= \gamma_i(e_{vi}^2, k_{bi} )   \\
			&= k_i \rho_i(e_{vi})  (k_{bi}^2 - e_{vi}^2) + \frac{ k_{bi}^4 }{k_{bi}^2 - e_{vi}^2}  \\
			&= k_i \rho_i(k_{bi} \sqrt{1 - e^{- V_{bi} }}) k_{bi}^2 \text{e}^{-V_{bi}} + k_{bi}^2 \text{e}^{V_{bi}} .
		\end{aligned}
		\label{eq.gamma_bar2}
	\end{equation}
	From \eqref{eq.gamma_bar2}, we obtain $\bar{\gamma}_i (s, k_{bi} ) = k_i \rho_i(k_{bi} \sqrt{1 - e^{- s }}) k_{bi}^2 \text{e}^{- s} + k_{bi}^2 \text{e}^{s} $.
	
	To show \eqref{eq.gamma_dot3}, noting that $k_i > 0$ and $\rho_i(\cdot)$ are non-decreasing and positive, and $k_{bi} \ge \underline{\epsilon}_b > 0 $, we have
	\begin{equation}
		\begin{aligned}
			\frac{\partial \bar{\gamma}_i (s, k_{bi} )}{\partial k_{bi}} =& k_i \frac{\partial \rho_i(k_{bi} \sqrt{1 - e^{- s }})}{\partial k_{bi}} k_{bi}^2 e^{-s}  \\
			&+ k_i \rho_i(k_{bi} \sqrt{1 - e^{- s }}) 2 k_{bi} \text{e}^{- s} + 2 k_{bi} \text{e}^{s}  \\
			\geq & 0.
		\end{aligned}
	\end{equation}
	Then, since $\dot{k}_{bi} \le 0$ by Assumption \ref{assmp.kbi_dot}, \eqref{eq.gamma_dot3} hold.
\end{proof}

To introduce the next lemma, let $\xi = {\rm col}(\xi_1, \cdots, \xi_N)$.

\begin{lem}\label{lem.W_dot}
	Under Assumptions \ref{assmp.graph} to \ref{assmp.ISS_Lyapunov},
 the closed-loop system composed of \eqref{eq.augment_system3} and the distributed controller \eqref{eq.controller} has the property that,
 for any $\xi_i (t) \in \mathcal{Z}_i, \ i = 1, \cdots, N$,
 there exist piecewise $C^1$  functions $V_i (\xi_i,t)$ satisfying,
	
	\begin{subequations}\label{eq.U_Ws-x}
		\begin{align}
			& \underline{V}_i(\xi_i) \le V_i (\xi_i, t) \le \bar{V}_i (\xi_i)  \label{eq.U_Ws-bx}\\
			&\underline{V}_i(\xi_i) \rightarrow \infty \text{ as } |\xi_i| \rightarrow 1, \ \forall t \ge 0 \label{eq.U_Ws-cx} \\
			&i = 1 \cdots N, \nonumber
		\end{align}
	\end{subequations}
	with positive definite $\underline{V}_i$ and $\bar{V}_i$, such that,
	\begin{equation}
		W(z, \xi, t): = U (z) + \sum_{i=1}^{N} V_i (\xi_i, t)
		\label{eq.W_BLF2}
	\end{equation}
	satisfies,  for any  $\xi_i (t) \in \mathcal{Z}_i, \ i = 1, \cdots, N$, and  all ${\rm col}(v_0, w) \in \mathbb{V}_0 \times \mathbb{W}$,
	\begin{equation}
	 	\dot{W}(z, \xi, t)  \le - \|z\|^2 - \| e \|^2 . \label{eq.W_dot_lemma}
	\end{equation}
\end{lem}
 \begin{proof}
	\textcolor{black}{We first construct} $V_i(\xi_i, t)$ and show that \eqref{eq.U_Ws-x} is satisfied.
	Since $H$ is an $\mathcal{M}$-matrix by Assumption \ref{assmp.graph}, by Theorem 2.5.3 of \cite{Horn1991}, there exist some positive definite diagonal matrices $P = {\rm diag}(p_1, \cdots, p_N)$ such that the matrix $P H + H^T P$ is positive definite.
	Let
	\begin{equation}
		V_i (\xi_i, t) = c_i b_i(\mu) p_i \int_{0}^{V_{bi}(\xi_i)} \bar{\gamma}_i (s, k_{bi}(t) ) ds
		\label{eq.Vi}
	\end{equation}
	where $c_i$ is a positive constant to be determined.
	Let
	\begin{subequations}\label{eq.Vi_bound}
		\begin{align}
			\bar{V}_i (\xi_i) =& c_i b_i(\mu) p_i  \nonumber \\
			&\times \int_{0}^{V_{bi}(\xi_i)} \left( k_i \rho_i(\bar{\epsilon}_b \sqrt{1 - e^{- s }}) \bar{\epsilon}_b^2 \text{e}^{-s} + \bar{\epsilon}_b^2 \text{e}^{s} \right) ds  \label{eq.Vi_bound-a}\\
			\underline{V}_i (\xi_i) &= c_i b_i(\mu) p_i  \nonumber  \\
			&\times \int_{0}^{V_{bi}(\xi_i)} \left( k_i \rho_i(\underline{\epsilon}_b \sqrt{1 - e^{- s }}) \underline{\epsilon}_b^2 \text{e}^{-s} + \underline{\epsilon}_b^2 \text{e}^{s} \right) ds, \label{eq.Vi_bound-b}
		\end{align}
	\end{subequations}
	\begingroup
which are positive definite for all $ |\xi_i| < 1$.  Then, from \eqref{eq.Vi}, we obtain $\underline{V}_i (\xi_i) \le V_i (\xi_i, t) \le \bar{V}_i (\xi_i)$ for all $ |\xi_i| < 1$. {\eqref{eq.U_Ws-bx} is satisfied.}
Since $V_{bi} (\xi_i) \rightarrow \infty$ as $|\xi_i| \rightarrow 1$, \eqref{eq.U_Ws-cx} is satisfied.
	Further, from Assumption \ref{assmp.kbi_dot} and Remark \ref{rem.kbi_dot},  $\underline{\epsilon}_b \le k_{bi}(t) \le \bar{\epsilon}_b$ for all $t \ge 0$.
	\par\endgroup

	 \textcolor{black}{Next, we derive \eqref{eq.W_dot_lemma}. Let}
	\begin{equation}
	\begin{aligned}
		V(\xi, t) =& \sum_{i=1}^{N} V_i(\xi_i, t) = \sum_{i=1}^{N} c_i b_i(\mu) p_i \int_{0}^{V_{bi}(\xi_i)} \bar{\gamma}_i (s, k_{bi}(t) ) ds.
	\end{aligned}
		\label{eq.Vb}
	\end{equation}
	Then the derivative of $V(\xi, t)$ along \eqref{eq.augment_system3} satisfies
	\begin{equation}
	\begin{aligned}
		\dot{V}(\xi, t) =& \sum_{i=1}^{N} \frac{\partial V_i }{\partial V_{bi}} \frac{\partial V_{bi}}{\partial \xi_i} \dot{\xi}_i + \sum_{i=1}^{N} \frac{\partial V_i }{\partial k_{bi}} \dot{k}_{bi}  \\
		=& \sum_{i=1}^{N} c_i b_i(\mu) p_i  \frac{\bar{\gamma}_i (V_{bi}, k_{bi} )}{k_{bi}^2 - e_{vi}^2} \left( - \frac{2 \dot{k}_{bi}}{k_{bi}} e_{vi}^2 \right.  \\
		&+ 2 e_{vi}  \sum_{j=1}^{N}  h_{ij} G_j(z_j, e_j, \mu) \\
		&\left. - 2 e_{vi} \sum_{j=1}^{N} h_{ij} b_j(\mu) c_j  \frac{\gamma_j(e_{vj}^2, k_{bj} ) }{k_{bj}^2 - e_{vj}^2} e_{vj} \right)  \\
		&+ \sum_{i=1}^{N} c_i b_i(\mu) p_i \int_{0}^{V_{bi}} \frac{\partial \bar{\gamma}_i(s, k_{bi} )}{\partial k_{bi}} \dot{k}_{bi} ds.
	\end{aligned}
	\label{eq.Vdot}
	\end{equation}
	 Next, we will derive an upper bound for  each term of \eqref{eq.Vdot} step by step. 
	 
	 \textbf{Step(i). For the first term of \eqref{eq.Vdot}}: For this term, we have
	\begin{equation}
	\begin{aligned}
		 &\sum_{i=1}^{N} c_i b_i(\mu) p_i  \frac{\bar{\gamma}_i (V_{bi}, k_{bi} )}{k_{bi}^2 - e_{vi}^2} \left( - \frac{2 \dot{k}_{bi}}{k_{bi}} \right) e_{vi}^2   \\
		 &\le \sum_{i=1}^{N}  \left[ \frac{b_i^2(\mu)}{2} \frac{\bar{\gamma}_i^2 (V_{bi}, k_{bi} )}{ (k_{bi}^2 - e_{vi}^2 )^2} + 2 c_i^2 p_i^2 \left( - \frac{\dot{k}_{bi}}{k_{bi}} \right)^2 \right] e_{vi}^2.
	\end{aligned}
	\label{eq.Vdot_first}
	\end{equation}
	
	\textbf{Step(ii). For the second term of \eqref{eq.Vdot}}:
	\color{black}
	To decouple the interconnection terms caused by the directed graph, we utilize Young’s inequality and the properties of the Laplacian matrix.
	\color{black}
	Then, this term has the following form:
	\begin{equation}
	\begin{aligned}
		&\sum_{i=1}^{N} c_i b_i(\mu) p_i \frac{ \bar{\gamma}_i (V_{bi}, k_{bi} ) }{k_{bi}^2 - e_{vi}^2} 2 e_{vi}  \sum_{j=1}^{N}  h_{ij} G_j(z_j, e_j, \mu)  \\
		&\le \sum_{i=1}^{N} c_i b_i(\mu) p_i \left[ b_i(\mu) \frac{ \bar{\gamma}_i^2 (V_{bi}, k_{bi} ) }{(k_{bi}^2 - e_{vi}^2)^2}  e_{vi}^2 \right. \\
		&\ \ \ \left. + \frac{1}{b_i(\mu)} \left( \sum_{j=1}^{N}  h_{ij} G_j(z_j, e_j, \mu) \right)^2 \right]  \\
		&= \sum_{i=1}^{N} c_i p_i  \frac{ b_i^2(\mu) \bar{\gamma}_i^2 (V_{bi}, k_{bi} ) }{(k_{bi}^2 - e_{vi}^2)^2} e_{vi}^2 \\
		&\ \ \  +  \sum_{i=1}^{N} c_i p_i \left( \sum_{j=1}^{N}  h_{ij} G_j(z_j, e_j, \mu) \right)^2.
	\end{aligned}
	\label{eq.Vdot_sec}
	\end{equation}
	Let $C = {\rm diag}(c_1, \cdots, c_N)$ and $\varphi = c_0 \| (C P)^{\frac{1}{2}} H \|^2 $. From \eqref{eq.functions_le2}, we have
	\begin{equation}
	\begin{aligned}
		&\sum_{i=1}^{N} c_i p_i \left( \sum_{j=1}^{N}  h_{ij} G_j(z_j, e_j, \mu) \right)^2  \\
		&=  \sum_{i=1}^{N} \left( \sqrt{ c_i p_i }  \sum_{j=1}^{N}  h_{ij} G_j(z_j, e_j, \mu) \right)^2  \\
		&= \left\|
		\begin{bmatrix}
			\sqrt{c_1 p_1}  \sum_{j=1}^{N}  h_{1j} G_j(z_j, e_j, \mu)  \\
			\vdots  \\
			\sqrt{c_N p_N}  \sum_{j=1}^{N}  h_{Nj} G_j(z_j, e_j, \mu)
		\end{bmatrix}
		\right\|^2  \\
		&= \|  (C P)^{\frac{1}{2}}  H G(z, e, \mu) \|^2  \\
		&\le \|  (C P)^{\frac{1}{2}} H\|^2 \|G(z, e, \mu) \|^2  \\
		&\le \varphi  \left(\sum_{i=1}^{N} \pi_i(z_i) \|z_i\|^2 + \sum_{i=1}^{N} \phi_i(e_i)e_i^2 \right)
	\end{aligned}
	\label{eq.Vdot_sec2}
	\end{equation}
	Substituting \eqref{eq.Vdot_sec2} into \eqref{eq.Vdot_sec} gives
	\begin{equation}
	\begin{aligned}
		&\sum_{i=1}^{N}  c_i b_i(\mu) p_i \frac{\bar{\gamma}_i (V_{bi}, k_{bi} )}{k_{bi}^2 - e_{vi}^2} 2 e_{vi}  \sum_{j=1}^{N}  h_{ij} G_j(z_j, e_j, \mu)  \\
		&\le \sum_{i=1}^{N}  c_i p_i  \frac{ b_i^2(\mu) \bar{\gamma}_i^2 (V_{bi}, k_{bi} ) }{(k_{bi}^2 - e_{vi}^2)^2} e_{vi}^2  \\
		&\ \ \ +    \varphi \sum_{i=1}^{N} \pi_i(z_i) \|z_i\|^2 + \varphi \sum_{i=1}^{N} \phi_i(e_i)e_i^2
	\end{aligned}
	\label{eq.Vdot_sec3}
	\end{equation}

\textbf{Step(iii). For the third term of \eqref{eq.Vdot}}:
In this step, we will show that the third term of \eqref{eq.Vdot} contributes a negative term to $\dot{V}$. For this purpose, we
let $B(\mu) = {\rm diag}(b_1(\mu), \cdots, b_N(\mu))$. We also denote weighted errors $\bar{e}_{vi}$ and their compact form $\bar{e}_v$ as follows:
	\begin{subequations}\label{eq.evi_bar}
	\begin{align}
		\bar{e}_{vi} =& \frac{\gamma_i(e_{vi}^2, k_{bi} )}{k_{bi}^2 - e_{vi}^2} e_{vi} = \frac{ \bar{\gamma}_i (V_{bi}, k_{bi} )}{k_{bi}^2 - e_{vi}^2} e_{vi} \\
		\bar{e}_v =& [\bar{e}_{v1}, \cdots \bar{e}_{vN}]^T .
	\end{align}
	\end{subequations}
To tackle the asymmetry caused by the directed graph, we let $\lambda_1 = \lambda_{min}(P H + H^T P)$, which is strictly positive.
	Then, the third term of \eqref{eq.Vdot} satisfies the following:
	\begin{equation}
	\begin{aligned}
		&\sum_{i=1}^{N} - 2 c_i b_i(\mu) p_i \bar{e}_{vi} \sum_{j=1}^{N} h_{ij} b_j(\mu) c_j  \bar{e}_{vj} \\
		&= - \bar{e}_v^T C B(\mu) (2 P H ) B(\mu) C \bar{e}_v  \\
		&= - \bar{e}_v^T C B(\mu) (P H + H^T P) B(\mu) C \bar{e}_v \\
		&\le - \lambda_1 \bar{e}_v^T C B(\mu) B(\mu) C \bar{e}_v  \\
		&= - \sum_{i=1}^{N} \lambda_1 c_i^2 b_i^2(\mu) \frac{\bar{\gamma}_i^2 (V_{bi}, k_{bi} )}{ (k_{bi}^2 - e_{vi}^2)^2} e_{vi}^2
	\end{aligned}
	\label{eq.Vdot_thir}
	\end{equation}

\textbf{Step(iv). For the last term of \eqref{eq.Vdot}}:
	Since $k_{bi}$ are non-increasing on every interval of differentiability,  $\dot{k}_{bi} \leq 0$. Thus, this term satisfies
	\begin{equation}
		\sum_{i=1}^{N} c_i b_i(\mu) p_i \int_{0}^{V_{bi}} \frac{\partial \bar{\gamma}_i(s, k_{bi} )}{\partial k_{bi}} \dot{k}_{bi} ds \le 0.
		\label{eq.Vdot_last}
	\end{equation}
	\eqref{eq.Vdot_last} implies that the last term of \eqref{eq.Vdot} can be neglected in the subsequent derivation.

\color{black}
	Now, following these four steps, we can obtain the upper bound of \eqref{eq.Vdot}.
	Substituting \eqref{eq.Vdot_first},  \eqref{eq.Vdot_sec3}, and \eqref{eq.Vdot_thir} into \eqref{eq.Vdot} gives
\color{black}
	\begin{equation}
	\begin{aligned}
		&\dot{V}(\xi, t) \\
		&\le  \sum_{i=1}^{N} \frac{b_i^2(\mu)}{2 } \frac{\bar{\gamma}_i^2 (V_{bi}, k_{bi} )}{ (k_{bi}^2 - e_{vi}^2 )^2} e_{vi}^2 + \sum_{i=1}^{N} 2 c_i^2 p_i^2  \left( - \frac{\dot{k}_{bi}}{k_{bi}} \right)^2 e_{vi}^2 \\
		&\ \ \ + \sum_{i=1}^{N} c_i  p_i  \frac{ b_i^2(\mu) \bar{\gamma}_i^2 (V_{bi}, k_{bi} ) }{(k_{bi}^2 - e_{vi}^2)^2} e_{vi}^2 \\
		&\ \ \ +  \varphi \sum_{i=1}^{N} \pi_i(z_i) \|z_i\|^2 + \varphi \sum_{i=1}^{N} \phi_i(e_i)e_i^2  \\
		&\ \ \ - \sum_{i=1}^{N} \lambda_1 c_i^2 b_i^2(\mu) \frac{\bar{\gamma}_i^2 (V_{bi}, k_{bi} )}{ (k_{bi}^2 - e_{vi}^2)^2} e_{vi}^2  \\
		&= \sum_{i=1}^{N} \frac{b_i^2(\mu)}{2 } \frac{\bar{\gamma}_i^2 (V_{bi}, k_{bi}  )}{ (k_{bi}^2 - e_{vi}^2 )^2} e_{vi}^2 + \sum_{i=1}^{N} 2 c_i^2 p_i^2  \left( - \frac{\dot{k}_{bi}}{k_{bi}} \right)^2 e_{vi}^2 \\
		&\ \ \ - \sum_{i=1}^{N} \left( \lambda_1 c_i - p_i  \right) c_i b_i^2(\mu) \frac{\bar{\gamma}_i^2 (V_{bi}, k_{bi} )}{ (k_{bi}^2 - e_{vi}^2)^2} e_{vi}^2  \\
		&\ \ \ + \varphi \sum_{i=1}^{N} \pi_i(z_i) \|z_i\|^2 + \varphi \sum_{i=1}^{N} \phi_i(e_i)e_i^2 .
	\end{aligned}
	\label{eq.Vdot2}
	\end{equation}
	\color{black}
	To ensure that the derivative of the Lyapunov function for the whole system is negative semi-definite, gains in \eqref{eq.Vdot2} must be appropriately designed.
	Specifically, 
	\color{black}
	for all $i = 1,2,\cdots, N$, let
	\begin{equation}
		c_i \ge {\rm max} \left\{\frac{ p_i + 1}{ \lambda_1 }, 1\right\}.
	\label{eq.ci}
	\end{equation}
	Then, substituting \eqref{eq.ci} into \eqref{eq.Vdot2} and noting $c_i \ge 1$ gives
    \begin{equation}
    \begin{aligned}
    	& \dot{V}(\xi, t) \\
    	&\le \sum_{i=1}^{N} \frac{b_i^2(\mu)}{2 } \frac{\bar{\gamma}_i^2 (V_{bi}, k_{bi} )}{ (k_{bi}^2 - e_{vi}^2 )^2} e_{vi}^2 + \sum_{i=1}^{N} 2 c_i^2 p_i^2  \left( - \frac{\dot{k}_{bi}}{k_{bi}} \right)^2 e_{vi}^2 \\
    	&\ \ \ - \sum_{i=1}^{N}  c_i b_i^2(\mu)  \frac{\bar{\gamma}_i^2 (V_{bi}, k_{bi} )}{ (k_{bi}^2 - e_{vi}^2)^2} e_{vi}^2  \\
    	&\ \ \ + \varphi \sum_{i=1}^{N} \pi_i(z_i) \|z_i\|^2 + \varphi \sum_{i=1}^{N} \phi_i(e_i)e_i^2  \\
    	&\le - \sum_{i=1}^{N} \frac{b_i^2(\mu)}{2 } \frac{\bar{\gamma}_i^2 (V_{bi}, k_{bi} )}{ (k_{bi}^2 - e_{vi}^2 )^2} e_{vi}^2 + \sum_{i=1}^{N} 2 c_i^2 p_i^2  \left( - \frac{\dot{k}_{bi}}{k_{bi}} \right)^2 e_{vi}^2 \\
    	&\ \ \ + \varphi \sum_{i=1}^{N} \pi_i(z_i) \|z_i\|^2 + \varphi \sum_{i=1}^{N} \phi_i(e_i)e_i^2 .
    \end{aligned}
	\label{eq.Vdot3}
    \end{equation}

	Let
	\begin{equation}
	\begin{aligned}
		W(z,\xi,t) = U (z) + V(\xi, t).
	\end{aligned}
	\label{eq.W}
	\end{equation}
	From \eqref{eq.V2-b} and \eqref{eq.Vdot3}, the derivative of $W(z,\xi,t)$ along the augmented error system \eqref{eq.augment_system3} satisfies
	\begin{equation}
	\begin{aligned}
		&\dot{W}(z,\xi,t) \\
		&=  \dot{U}(z)  + \dot{V}(\xi, t)\\
		&\le - \sum_{i=1}^{N} [\Theta_i(z_i) - \varphi \pi_i(z_i)] \| z_i \|^2  + \sum_{i=1}^{N} [\hat{\delta} \hat{\varkappa}_i (e_i) + \varphi \phi_i(e_i)] e_i^2  \\
		&\ \ \  - \sum_{i=1}^{N} \frac{b_i^2(\mu)}{2} \frac{\bar{\gamma}_i^2 (V_{bi}, k_{bi} )}{ (k_{bi}^2 - e_{vi}^2 )^2} e_{vi}^2 + \sum_{i=1}^{N} 2 c_i^2 p_i^2  \left( - \frac{\dot{k}_{bi}}{k_{bi}} \right)^2 e_{vi}^2 .
	\end{aligned}
	\label{eq.W_dot}
	\end{equation}
	\color{black}
	To dominate the positive terms arising from the interconnections and uncertainties in \eqref{eq.W_dot}, we design the smooth functions $\Theta_i$ and $\bar{\phi}_i$ as follows
	\color{black}
	\begin{subequations}\label{eq.auxiliary_function}
	\begin{align}
			&\Theta_i(z_i) \ge \varphi \pi_i(z_i) + 1  \label{eq.auxiliary_function-a} \\
		&\bar{\phi}_i(e_i) \ge \max\{\hat{\varkappa}_i(e_i), \phi_i(e_i)\}.  \label{eq.auxiliary_function-b}
	\end{align}
	\end{subequations}
Then
	\begin{equation}
		\left[ \Theta_i(z_i) - \varphi \pi_i(z_i) \right] \ge 1 .
		\label{eq.W_dot_sec1}
	\end{equation}
\color{black}
Letting $\bar{\phi}(e) = \sum_{i=1}^{N} \bar{\phi}_i(e_i) e_i^2$,
\color{black}
using Lemma 7.8 in \cite{Huang2004} and the fact that  $e = H^{-1} e_v$ gives
	\begin{equation}
	\begin{aligned}
		&\sum_{i=1}^{N} [\hat{\delta} \hat{\varkappa}_i (e_i) + \varphi \phi_i(e_i)] e_i^2 \le (\hat{\delta}+\varphi) \sum_{i=1}^{N} \bar{\phi}_i(e_i) e_i^2  \\
		&= (\hat{\delta}+\varphi) \bar{\phi}(e) = (\hat{\delta}+\varphi) \bar{\phi}(H^{-1} e_v)  \le \delta \sum_{i=1}^{N} \tilde{\phi}_i(e_{vi}) e_{vi}^2
	\end{aligned}
	\label{eq.W_dot_sec2}
	\end{equation}
	where $\delta \geq \hat{\delta}+\varphi $ is a known constant.
	
	Substituting \eqref{eq.auxiliary_function-a} and \eqref{eq.W_dot_sec2} into \eqref{eq.W_dot} gives
	\begin{equation}
	\begin{aligned}
		&\dot{W}(z,\xi,t) \\
		&\le - \sum_{i=1}^{N} \| z_i \|^2 +  \sum_{i=1}^{N} \delta \tilde{\phi}_i(e_{vi}) e_{vi}^2 \\
		&\ \ \ - \sum_{i=1}^{N} \frac{b_i^2(\mu)}{2} \frac{\bar{\gamma}_i^2 (V_{bi}, k_{bi} )}{ (k_{bi}^2 - e_{vi}^2 )^2} e_{vi}^2 + \sum_{i=1}^{N} 2 c_i^2 p_i^2  \left( - \frac{\dot{k}_{bi}}{k_{bi}} \right)^2 e_{vi}^2 .
	\end{aligned}
	\label{eq.W_dot2}
	\end{equation}
	From \eqref{eq.gamma} and the fact that $\frac{ k_{bi}^4(t) }{ (k_{bi}^2(t) - e_{vi}^2)^2 }\ge 1$, we obtain that $\frac{\bar{\gamma}_i^2 (V_{bi}, k_{bi} )}{ (k_{bi}^2 - e_{vi}^2 )^2}$ satisfy
	\begin{equation}
	\begin{aligned}
		\frac{\bar{\gamma}_i^2 (V_{bi}, k_{bi} )}{ (k_{bi}^2 - e_{vi}^2 )^2} =& \left(k_i \rho_i(e_{vi}) + \frac{ k_{bi}^4(t) }{ (k_{bi}^2(t) - e_{vi}^2)^2 } \right)^2  \\
		\ge& k_i \rho_i(e_{vi}) + \frac{ k_{bi}^4(t) }{ (k_{bi}^2(t) - e_{vi}^2)^2 }  \\
		\ge& k_i \rho_i(e_{vi}) .
	\end{aligned}
	\label{eq.gamma_to_hatk}
	\end{equation}
	Substituting \eqref{eq.gamma_to_hatk} to \eqref{eq.W_dot2}  gives
	\begin{equation}
	\begin{aligned}
		&\dot{W}(z,\xi,t) \\
		&\le - \sum_{i=1}^{N} \| z_i \|^2  - \sum_{i=1}^{N} \frac{b_i^2(\mu)}{2 } \left[  k_i \rho_i(e_{vi}) -  \frac{4 c_i^2 p_i^2}{b_i^2(\mu)}  \left( - \frac{\dot{k}_{bi}}{k_{bi}} \right)^2  \right.  \\
		&\ \ \ \left. - \frac{2 \delta}{b_i^2(\mu)}  \tilde{\phi}_i(e_{vi})   \right] e_{vi}^2 .
	\end{aligned}
	\label{eq.W_dot3}
	\end{equation}
Let  $\Lambda_{bi} = \sup_{t \ge 0} \left(  \frac{ -\dot{k}_{bi}(t) }{k_{bi}(t)}  \right)$. Then, by Assumption \ref{assmp.kbi_dot},  $\Lambda_{bi}$ is finite.
\textcolor{black}{To make $\dot{W} \le 0$, choose} $k_i$ and $\rho_i(e_{vi})$ such that
\begin{equation}\label{eq.k^*}
	k_i \rho_i(e_{vi}) \ge \frac{1}{\underline{b}_i^2} \left( 4 c_i^2 p_i^2 \Lambda_{bi}^2 + 2 \delta \tilde{\phi}_i(e_{vi}) + \frac{2 }{\lambda_{min}(H^T H)} \right).
\end{equation}
A simple but conservative way to ensure \eqref{eq.k^*} is to let $\rho_i(e_{vi}) \ge \max \left( \tilde{\phi}_i(e_{vi}), 1  \right)$ and $k_i \ge  \frac{4 c_i^2 p_i^2}{\underline{b}_i^2} \Lambda_{bi}^2 + \frac{2 \delta}{\underline{b}_i^2} + \frac{2 }{\underline{b}_i^2 \lambda_{min}(H^T H)}$.
	Then, we obtain
	\begin{equation}
	\begin{aligned}
		\dot{W}(z,\xi,t) &\le - \sum_{i=1}^{N}  \| z_i \|^2  - \frac{1}{\lambda_{min}(H^T H)} \|e_v\|^2  \\
		&\le  - \|z\|^2 - \|e\|^2.
	\end{aligned}
	\label{eq.W_dot5}
	\end{equation}
	\eqref{eq.W_dot_lemma} is satisfied. The proof is completed.
\end{proof}

\begin{thm}\label{thm.1}
	Under Assumptions \ref{assmp.graph} to \ref{assmp.ISS_Lyapunov},  \textcolor{black}{controller \eqref{eq.controller} solves Problem} \ref{pro.1}.
\end{thm}

\begin{proof}
By Assumption~\ref{assmp.kbi_dot} and the continuity of $e_{vi}$, the constraints remain satisfied at $t_j^+$ whenever they hold at $t_j^-$.
Lemma~\ref{lem.W_dot} shows that all conditions of Lemma~\ref{lem.blf} are satisfied on each $[t_j,t_{j+1})$.
Thus, Part~(iii) follows by applying Lemma~\ref{lem.blf} successively.

	Next, we will prove Parts (i) and (ii) of  Problem \ref{pro.1}. Since $|e_{vi}(t)| < k_{bi}(t)$ for all $t \ge 0$, by Lemma \ref{lem.W_dot},  we have $\dot{W}(z,\xi,t) \le 0$, $\forall t \ge 0$. Noting $W(z,\xi,t)$ is positive definite, $\dot{W}(z,\xi,t) \le 0$, $\forall t \ge 0$, and $W(z, \xi, t)$ does not increase across the jump instants by Assumption \ref{assmp.kbi_dot}, we have $\lim_{t \rightarrow +\infty} W(z,\xi,t)$ exists and is finite \cite{Binmore1982}. Thus, $z$, $\xi$, $\frac{1}{1 - \xi_i^2}$ and hence $e$ are bounded.
	Let $Z(t) =  \int_{0}^{t} \sum_{i=1}^{N} (\|z_i(\tau)\|^2 + |e_i(\tau)|^2) d \tau$. Then,
	\begin{equation}
		\dot{Z}(t) =	\sum_{i=1}^{N} (\|z_i(t)\|^2 + |e_i(t)|^2)
		\end{equation}	
	and, from \eqref{eq.augment_system3} and \eqref{eq.controller}	
		\begin{equation}
		\begin{aligned}
			\ddot{Z}(t) =& \sum_{i=1}^{N} ( 2 z_i^T(t) \dot{z}_i(t) + 2  e_i(t) \dot{e}_i(t) )  \\
			=& \sum_{i=1}^{N}  \left( 2 z_i^T(t) F_i(z_i, e_i, \mu) + 2  e_i(t) G_i(z_i, e_i, \mu)  \right)\\
			&- \sum_{i=1}^{N} 2  e_i(t) b_i(\mu) c_i \frac{\gamma_i(e_{vi}^2, k_{bi} )}{k_{bi}^2 - e_{vi}^2} e_{vi}.
		\end{aligned}
		\label{eq.Z_ddot}
	\end{equation}
	 Since $|e_{vi}(t)| < k_{bi}(t)$ and $z_i(t)$, $e_i(t)$, and $\frac{1}{1 - \xi_i^2}$ are bounded, from \eqref{eq.Z_ddot}, $\ddot{Z}(t)$ is bounded over $[0, \infty)$.
Nevertheless, under Assumption \ref{assmp.kbi_dot}, we can only guarantee that
 $k_{bi}(t)$ is piecewise continuous. Thus, $\dot{Z}(t)$ is only piecewise differentiable. Therefore, the Barbalat's Lemma cannot be invoked. To circumvent this difficulty,
	 we will use the generalized Barbalat's Lemma. In fact, under Assumption \ref{assmp.kbi_dot}, $k_{bi}(t), i = 1, \cdots, N$
	 are piecewise continuous. Denote
	 \textcolor{black}{the discontinuous points of $k_{bi}(t), i = 1, \cdots, N$, by} $t_1, t_2, \cdots$, then $Z(t)$ satisfies the following three conditions
	\begin{itemize}
		\item[1)] $\lim_{t \rightarrow \infty} Z(t)$ exists;
		
		\item[2)] $Z(t)$  is twice differentiable on each time interval $[t_s, t_{s+1}), ~s =0, 1, 2, \cdots$;
		
		\item[3)] $\ddot{Z}(t)$ is bounded over $[0, \infty)$ since $k_{bi}(t), i = 1, \cdots, N$ are bounded.
	\end{itemize}
	By  the generalized Barbalat's Lemma (Corollary 2.5 in \cite{Cai2022}), we have $\lim_{t \rightarrow +\infty} \dot{Z}(t) = 0$,  which implies $\lim_{t \rightarrow +\infty} z_i(t) = 0$ and $\lim_{t \rightarrow +\infty} e_i(t) = 0$ for all $i = 1, \cdots, N$. Parts (i) and (ii) of Problem \ref{pro.1} are thus satisfied.
		\end{proof}
		
\color{black}
\begin{rem}
	The control law \eqref{eq.controller} \textcolor{black}{contains a few design parameters $c_i$, $k_i$, and the bounding function $\rho_i(\cdot)$.} 
	To successfully solve Problem 1, it suffices that the gains $c_i$ satisfy \eqref{eq.ci} and that $k_i$ and $\rho_i(\cdot)$ satisfy \eqref{eq.k^*}.
	Additionally,  the parameter $\delta$ is chosen such that $\delta \geq \hat{\delta} + \varphi$, and the auxiliary functions $\Theta_i(\cdot)$, $\bar{\phi}_i(\cdot)$ are selected to satisfy \eqref{eq.auxiliary_function-a} and \eqref{eq.auxiliary_function-b}, respectively.
\end{rem}
\color{black}

\section{An Example}
In this section, we will apply our approach to the multiple generalized Lorenz systems described as follows \cite{Crespo2003}, \cite{Xu2010}:
\begin{subequations}\label{eq.Lorenz_original}
	\begin{align}
		\dot{\zeta}_{1i} &= l_{1i} \zeta_{1i} + l_{2i} \zeta_{2i}  \\
		\dot{\zeta}_{2i} &= l_{3i} \zeta_{1i} + l_{4i} \zeta_{2i} - \zeta_{1i} \zeta_{3i} + b_i u_i \\
		\dot{\zeta}_{3i} &= l_{5i} \zeta_{3i} + \zeta_{1i} \zeta_{2i}  \\
		y_i &= \zeta_{2i}
	\end{align}
\end{subequations}
where $(l_{1i}, l_{2i}, l_{3i}, l_{4i}, l_{5i}, b_i)$ is an unknown constant vector, satisfying $l_{1i} < 0$, $l_{5i} < 0$, and $b_i > 0$ for all $i = 1, 2, \cdots, N$ and undergoing some perturbation $w$. The exosystem \eqref{eq.exosystem} is given by
\begin{equation}
\begin{aligned}
  \begin{bmatrix}
		\dot{v}_1  \\
		\dot{v}_2
	\end{bmatrix}
	&=
	A_1
	\begin{bmatrix}
		v_1  \\
		v_2
	\end{bmatrix}  \\
y_0 &= v_1
\end{aligned}
\label{eq.exosystem_example}
\end{equation}
where
\begin{equation}
A_1 =
\begin{bmatrix}
	0  &  \sigma  \\
	- \sigma  &  0
\end{bmatrix}
\nonumber
\end{equation}
with $\sigma = 1.2$. \textcolor{black}{The regulated errors are} $e_i = y_i - y_0 = \zeta_{2i} - v_1$.

By letting $(x_{1i}, x_{2i}, y_i) = (\zeta_{1i}, \zeta_{3i}, \zeta_{2i})$, we can put the system \eqref{eq.Lorenz_original} in the standard form \eqref{eq.nonlinear_system} as follows:
\begin{subequations}\label{eq.Lorenz}
	\begin{align}
		\dot{x}_{1i} & = l_{1i} x_{1i} + l_{2i} y_i  \label{eq.Lorenz-a}\\
		\dot{x}_{2i} & = l_{5i} x_{2i} + x_{1i} y_i  \label{eq.Lorenz-b}\\
		\dot{y}_i & = l_{3i} x_{1i} - x_{1i} x_{2i} + l_{4i} y_i + b_i u_i \label{eq.Lorenz-c}\\
		e_i & = y_i - v_1.  \label{eq.Lorenz-d}
	\end{align}
\end{subequations}

Specifically, let $l_i = (\bar{l}_{1i}, \bar{l}_{2i}, \bar{l}_{3i}, \bar{l}_{4i}, \bar{l}_{5i}, b_{ni}) + (w_{1i}, w_{2i}, w_{3i}, w_{4i}, w_{5i}, w_{bi} )$,
where $(\bar{l}_{1i}, \bar{l}_{2i}, \bar{l}_{3i}, \bar{l}_{4i}, \bar{l}_{5i}, b_{ni})$ is the nominal value of $l_i$,
and $w_i = {\rm col}(w_{1i}, w_{2i}, w_{3i}, w_{4i}, w_{5i}, w_{bi})$ is the uncertainty of $l_i$
satisfying $w_i \in \mathbb{W}$, where
\begin{equation}
\begin{aligned}
	\mathbb{W} \subseteq \left\{w_i \in \mathbb{R}^6: \bar{l}_{1i} + w_{1i} < 0, \bar{l}_{5i} + w_{5i} < 0, b_{ni} + w_{bi} > 0 \right\}
\end{aligned}	
\end{equation}
for all $i = 1, \cdots, N$.

\begin{figure}[htbp]
	\centering
	\includegraphics[scale=0.5]{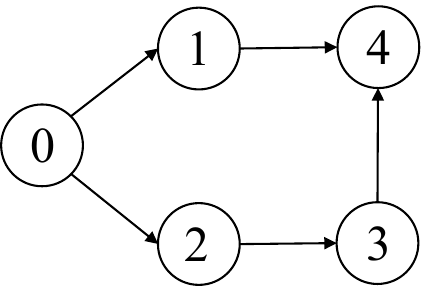}
	\caption{The network topology.}
	\label{fig.network_topology}
\end{figure}

Assume $N=4$ and the communication graph among the five agents is shown in Fig. \ref{fig.network_topology}, which satisfies   Assumption \ref{assmp.graph}.

Chapter 10 of reference \cite{Cai2022} has studied the cooperative output regulation problem of the same system, and has given solutions $\mathbf{x}_i (v,w)$ and $\mathbf{u}_i(v,w)$ of the regulator equations,  the specific values of the steady-state generator \eqref{eq.generator} and the internal model \eqref{eq.internal_model}. It has also verified Assumptions \ref{assmp.regular_equation}, \ref{assmp.u}, and \ref{assmp.ISS_Lyapunov}.
Specifically, the solution of the regulator equations are as follows:
\begin{equation}
\begin{aligned}
\mathbf{x}_i (v,w) =&
\begin{bmatrix}
	\mathbf{x}_{1i} (v,w)  \\
	\mathbf{x}_{2i} (v,w)
\end{bmatrix}  \\
=&
\begin{bmatrix}
	r_{1i} v_1 + r_{2i} v_2  \\
	r_{3i} v_1^2 + r_{4i} v_2^2 + r_{5i} v_1 v_2
\end{bmatrix}
\end{aligned}
\end{equation}
where
\begin{equation}
	\begin{aligned}
		r_{1i} & = - \frac{l_{1i} l_{2i}}{\sigma^2 + l_{1i}^2}  \\
		r_{2i} & = - \frac{l_{2i} \sigma}{\sigma^2 + l_{1i}^2}  \\
		r_{3i} & = - \frac{ (l_{5i}^2 + 2 \sigma^2) r_{1i} - l_{5i} \sigma r_{2i} }{l_{5i} (l_{5i}^2 + 4 \sigma^2)}  \\
		r_{4i} & = \frac{r_{5i} \sigma}{l_{5i}}  \\
		r_{5i} & = - \frac{r_{2i} l_{5i} + 2 \sigma r_{1i}}{l_{5i}^2 + 4 \sigma^2},
	\end{aligned}
	\nonumber
\end{equation}
and
\begin{equation}
	\begin{aligned}
		\mathbf{u}_i(v,w) = & \ c_{1i} v_1 + c_{2i} v_2 + c_{3i} v_1^3 + c_{4i} v_2^3 \\
		&+ c_{5i} v_1^2 v_2 + c_{6i} v_1 v_2^2
	\end{aligned}
\end{equation}
where
\begin{equation}
	\begin{aligned}
		c_{1i} & = - b_i^{-1}(l_{4i} + l_{3i} r_{1i})  \\
		c_{2i} & = b_i^{-1} (\sigma - l_{3i} r_{2i})  \\
		c_{3i} & = b_i^{-1} r_{1i} r_{3i}  \\
		c_{4i} & = b_i^{-1} r_{2i} r_{4i}  \\
		c_{5i} & = b_i^{-1} (r_{2i} r_{3i} + r_{1i} r_{5i})  \\
		c_{6i} & = b_i^{-1} (r_{1i} r_{4i} + r_{2i} r_{5i}).
	\end{aligned}
	\nonumber
\end{equation}
Moreover, $\mathbf{u}_i(v,w)$ satisfies the following:
\begin{equation}
	\frac{d^4 \mathbf{u}_i(v,w)}{d t^4} + 9 \sigma^4 \mathbf{u}_i(v,w) + 10 \sigma^2 \frac{d^2 \mathbf{u}_i(v,w)}{d t^2} = 0.
\end{equation}
Thus, there exists a steady-state generator in the form of \eqref{eq.generator}:
\begin{subequations}
	\begin{align}
		\dot{\tau}_i(v,w) &= \Phi_i \tau_i(v,w) \\
		\mathbf{u}_i(v,w) & = \Gamma_i \tau_i(v,w).
	\end{align}
\end{subequations}
where
\begin{equation}
	\begin{aligned}
		\tau_i(v,w) &= \begin{bmatrix}
			\mathbf{u}_i(v,w)  \\
			\mathcal{L}_{A_1 v} \mathbf{u}_i(v,w)  \\
			\mathcal{L}_{A_1 v}^2 \mathbf{u}_i(v,w)  \\
			\mathcal{L}_{A_1 v}^3 \mathbf{u}_i(v,w)
		\end{bmatrix},  \\
		\Phi_i  &=
		\begin{bmatrix}
			0   &  1   &  0   &  0  \\
			0   &  0   &  1   &  0  \\
			0   &  0   &  0   &  1  \\
			-9 \sigma^4 & 0 & -10 \sigma^2 & 0
		\end{bmatrix},
		\Gamma_i =
		\begin{bmatrix}
			1 \\
			0 \\
			0 \\
			0
		\end{bmatrix}^T
	\end{aligned}
	\nonumber
\end{equation}
and the internal model of the system \eqref{eq.Lorenz} has the following form
\begin{equation}
	\dot{\eta}_i = M_i \eta_i + N_i u_i
	\label{eq.internal_model_example}
\end{equation}
where $(M_i,N_i)$ is any controllable pair in the following form
\begin{equation}
	M =
	\begin{bmatrix}
		0   &  1   &  0   &  0  \\
		0   &  0   &  1   &  0  \\
		0   &  0   &  0   &  1  \\
		-4 & -12 & -13 & -6
	\end{bmatrix},
	N =
	\begin{bmatrix}
		0  \\
		0  \\
		0  \\
		1
	\end{bmatrix}.
	\nonumber
\end{equation}
\color{black}
It can be verified that $M$ is Hurwitz. Thus, the Sylvester equation \eqref{eq.sylvester} gives
\color{black}
\begin{equation}
	\Psi_i = \Gamma_i T_i^{-1} =
	\begin{bmatrix}
		4 - 9\sigma^4 & 12 & 13-10 \sigma^2 & 6
	\end{bmatrix}
\end{equation}

At this point, by performing the coordinate and input transformation \eqref{eq.coordinate_transformation} for the augmented system composed of \eqref{eq.Lorenz} and \eqref{eq.internal_model_example}, we can obtain the following new system
\begin{subequations}\label{eq.augment_system_example}
	\begin{align}
		\dot{\bar{x}}_{1i} &= l_{1i} \bar{x}_{1i} + l_{2i} e_i  \label{eq.augment_system_example-a}\\
		\dot{\bar{x}}_{2i} &= l_{5i} \bar{x}_{2i} + (\bar{x}_{1i} + \mathbf{x}_{1i})(e_i + v_1) - \mathbf{x}_{1i} v_1  \label{eq.augment_system_example-b}\\
		\dot{\tilde{\eta}}_i &= M_i \tilde{\eta}_i + M_i N_i b_i^{-1} e_i - N_i b_i^{-1} \bar{g}_i(\bar{x}_{1i}, \bar{x}_{2i}, e_i, \mu)  \\
		\dot{e}_i &= \bar{g}_i(\bar{x}_{1i}, \bar{x}_{2i}, e_i, \mu) + b_i \Psi_i \tilde{\eta}_i + \Psi_i N_i e_i + b_i (u_i - \Psi_i \eta_i)
	\end{align}
\end{subequations}
where $ \bar{g}_i(\bar{x}_{1i}, \bar{x}_{2i}, e_i, \mu) = l_{3i} \bar{x}_{1i} + l_{4i} e_i - (\bar{x}_{1i} + \mathbf{x}_{1i})(\bar{x}_{2i} + \mathbf{x}_{2i}) + \mathbf{x}_{1i} \mathbf{x}_{2i} $.
Further, letting $z_i = {\rm col}(\bar{x}_{1i}, \bar{x}_{2i}, \tilde{\eta}_i )$ and
\begin{subequations}
	\begin{align}
		&F_i(z_i,e_i,\mu) \nonumber\\
		&=
		\begin{bmatrix}
			l_{1i} \bar{x}_{1i} + l_{2i} e_i  \\
			l_{5i} \bar{x}_{2i} + (\bar{x}_{1i} + \mathbf{x}_{1i})(e_i + v_1) - \mathbf{x}_{1i} v_1  \\
			M_i \tilde{\eta}_i + M_i N_i b_i^{-1} e_i - N_i b_i^{-1} \bar{g}_i(\bar{x}_{1i}, \bar{x}_{2i}, e_i, \mu)
		\end{bmatrix}  \\
		& G_i(z_i,e_i,\mu) = \bar{g}_i(\bar{x}_{1i}, \bar{x}_{2i}, e_i, \mu) + b_i \Psi_i \tilde{\eta}_i + \Psi_i N_i e_i  \nonumber \\
		&= l_{3i} \bar{x}_{1i} + l_{4i} e_i - (\bar{x}_{1i} + \mathbf{x}_{1i})(\bar{x}_{2i} + \mathbf{x}_{2i}) + \mathbf{x}_{1i} \mathbf{x}_{2i}  \nonumber\\
		&\ \ \ + b_i \Psi_i \tilde{\eta}_i + \Psi_i N_i e_i,
	\end{align}
\end{subequations}
we can put the augmented system \eqref{eq.augment_system_example} in the standard form \eqref{eq.augment_system3} as follows:
\begin{subequations}\label{eq.augment_system3_example}
	\begin{align}
		\dot{z}_i &= F_i(z_i, e_i, \mu)  \label{eq.augment_system3_example-a}\\
		\dot{e}_i &= G_i(z_i, e_i, \mu) + b_i (u_i - \Psi_i \eta_i)   \label{eq.augment_system3_example-b}
	\end{align}
\end{subequations}
Reference  \cite{Cai2022}  has also verified that Assumption \ref{assmp.ISS_Lyapunov} is satisfied by the following  Lyapunov function candidate for $(\bar{x}_{1i}, \bar{x}_{2i})$ subsystem of \eqref{eq.augment_system_example}:
\begin{equation}
	U_{0i} = \frac{\hbar_1}{2} \bar{x}_{1i}^2 + \frac{\hbar_1}{4} \bar{x}_{1i}^4 + \frac{\hbar_1}{8} \bar{x}_{1i}^8 + \frac{\hbar_2}{2} \bar{x}_{2i}^2 + \frac{\hbar_2}{4} \bar{x}_{2i}^4
\end{equation}
for some $\hbar_1, \hbar_2 > 0$, whose derivative  along the trajectory of the subsystems \eqref{eq.augment_system_example-a} and \eqref{eq.augment_system_example-b} satisfies
\begin{equation}
	\dot{U}_{0i} \le - \ell_{1i} \bar{x}_{1i}^2 - \ell_{2i} \bar{x}_{1i}^4 - \ell_{3i} \bar{x}_{1i}^8 - \ell_{4i} \bar{x}_{2i}^2 -\ell_{5i} \bar{x}_{2i}^4  + \ell_{6i} e_i^2 + \ell_{7i} e_i^8
\end{equation}
with $\ell_{1i}, \ell_{2i}, \ell_{3i}, \ell_{4i}, \ell_{5i}, \ell_{6i}, \ell_{7i} > 0$. That is,  Assumption \ref{assmp.ISS_Lyapunov} is satisfied.

Next, we are ready to design our control law. For this purpose,
we set performance constraint functions as follows:
\begin{subequations}
\begin{align}
	k_{ci} &= 0.25 - 0.1375 \arctan (3t), \ i = 1, 2, \\
	k_{ci} &= 0.5 - 0.3 \arctan (3t), \ i = 3, 4.
\end{align}
\end{subequations}
Then from Fig. \ref{fig.network_topology}, we have
\begin{equation}
H=
\begin{bmatrix}
	1   &  0  &  0  &  0  \\
	0  &  1   &  0  &  0  \\
	0  & -1   &  1  &  0  \\
   -1  &  0   & -1 &  2
\end{bmatrix},
H^{-1}=
\begin{bmatrix}
	1   &  0  &  0  &  0  \\
	0  &  1   &  0  &  0  \\
	0  &  1   &  1  &  0  \\
  0.5 &  0.5 & 0.5 & 0.5
\end{bmatrix}
\end{equation}
with $\bar{h}_1 = 1$, $\bar{h}_2 = 1$, $\bar{h}_3 = 2$, and $\bar{h}_4 = 2$. Thus, from \eqref{eq.kbi}, the constraint functions for $e_{vi}$ are as follows
\begin{subequations}\label{eq.kb_example}
	\begin{align}
		k_{b1} &= \min \left( \frac{k_{c1}}{\bar{h}_1}, \frac{k_{c4}}{\bar{h}_4} \right) = 0.25 - 0.15 \arctan (3t)  \\
		k_{b2} &= \min \left( \frac{k_{c2}}{\bar{h}_2}, \frac{k_{c3}}{\bar{h}_3}, \frac{k_{c4}}{\bar{h}_4} \right) = 0.25 - 0.15 \arctan (3t)   \\
		k_{b3} &= \min \left( \frac{k_{c3}}{\bar{h}_3}, \frac{k_{c4}}{\bar{h}_4} \right) = 0.25 - 0.15 \arctan (3t)   \\
		k_{b4} &= \min \left( \frac{k_{c4}}{\bar{h}_4} \right) = 0.25 - 0.15 \arctan (3t).
	\end{align}
\end{subequations}
\color{black}
Simulation is performed with the nominal parameters for the system \eqref{eq.Lorenz_original}  set as $(\bar{l}_{1i}, \bar{l}_{2i}, \bar{l}_{3i}, \bar{l}_{4i}, \bar{l}_{5i}, b_{ni}) =(-10, 10, 28, -1, -8/3, 1.45) $,  $w_i = {\rm col}(1, 1, 1, 1, 1, 0.55)$ for all $i = 1, \cdots, N$.
\color{black}
Besides, there exists $P = I_4$ such that $P H + H^T P$ is positive definite with $\lambda_1 = \lambda_{min}(P H + H^T P) = 0.7717$.
Here, $\tilde{\phi}_i(e_{vi}) = (e_{vi}^6+1)$ by \cite{Cai2022}, $\underline{b}_i = 0.9, \lambda_1 = 0.7717, \lambda_{min}(H^T H) = 0.3115, p_i = 1, \Lambda_{bi} = 2.0111$.
Other design parameters and functions in the controller \eqref{eq.controller} are set as $c_i = 2.6$, $\rho_i(e_{vi}) = (e_{vi}^6 + 1)$, and $\gamma_i = k_i \times (e_{vi}^6 + 1) (k_{bi}^2(t) - e_{vi}^2) + \frac{ k_{bi}^4(t) }{k_{bi}^2(t) - e_{vi}^2}$ with $k_i = 250$, $i = 1, \cdots, N$. 

\begin{figure}[!htb]
	\centering
	\includegraphics[scale=0.8]{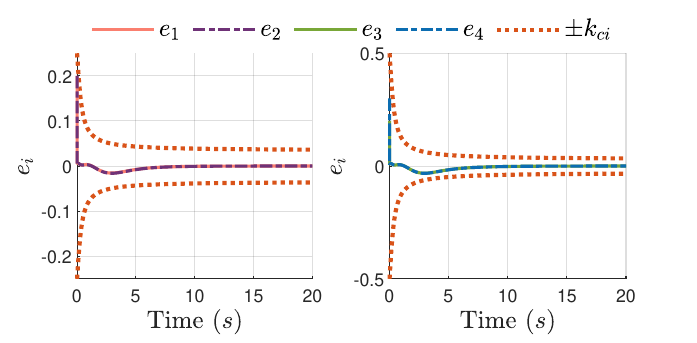}
	\caption{Response of the tracking errors $e_i$ under control law \eqref{eq.controller}.}
	\label{fig.ei_BLF}
\end{figure}

\begin{figure}[htbp]
	\centering
	\includegraphics[scale=0.8]{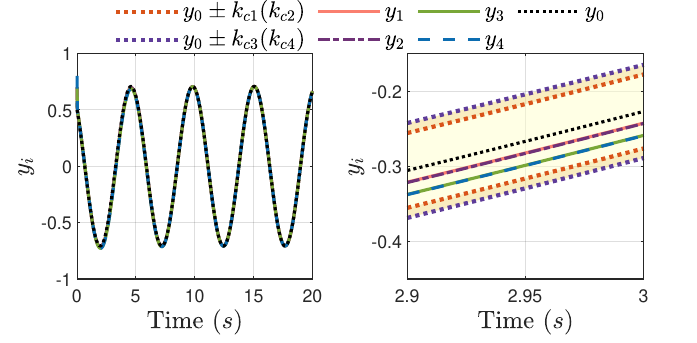}
	\caption{Tracking performance of $y_i$ under control law \eqref{eq.controller}.}
	\label{fig.yi_BLF}
\end{figure}

The initial values of the system \eqref{eq.Lorenz_original} are set as $(\zeta_{11}(0), \zeta_{21}(0), \zeta_{31}(0)) = (0.3,0.7,0.1)$,
$(\zeta_{12}(0), \zeta_{22}(0), \zeta_{32}(0)) = (0.1,0.7,0.1)$,
$(\zeta_{13}(0), \zeta_{23}(0), \zeta_{33}(0)) = (0.3,0.7,0.2)$,
$(\zeta_{14}(0), \zeta_{24}(0), \zeta_{34}(0)) = (-0.2,0.8,0.1)$. For the leader system \eqref{eq.exosystem_example}, the initial values are set as $(v_1(0), v_2(0)) = (0.5,-0.5)$. Besides, for all $i = 1, \cdots, N$, the initial values for the internal model systems \eqref{eq.internal_model_example} are set as $\eta_i(0) = {\rm col}(0, 0, 0, 0)$.
The simulation results for the performance of the control law \eqref{eq.controller} are shown in Figs. \ref{fig.ei_BLF} and \ref{fig.yi_BLF}.  It can be seen that the control law indeed achieves satisfactory performance for both the transient stage and the steady state stage,
\color{black}
and the minimum distances between $e_1, e_2, e_3,$ and $e_4$ and their performance constraint boundaries are $0.0327, 0.0323, 0.0276,$ and $0.0273$, respectively.
\color{black}


\begin{figure}[!htb]
	\centering
	\includegraphics[scale=0.8]{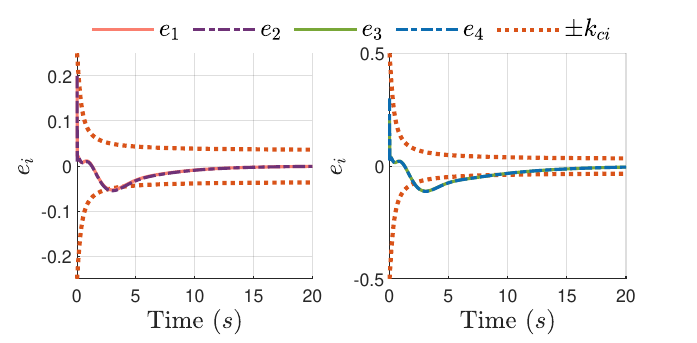}
	\caption{Response of the tracking errors $e_i$ under control law \eqref{eq.controller_example1}.}
	\label{fig.ei_origin}
\end{figure}

\begin{figure}[htbp]
	\centering
	\includegraphics[scale=0.8]{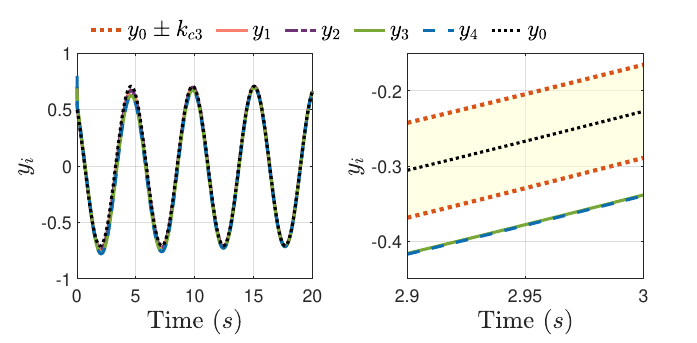}
	\caption{Tracking performance of $y_i$ under control law \eqref{eq.controller_example1}.}
	\label{fig.yi_origin}
\end{figure}

It is interesting to compare the performance of the control law \eqref{eq.controller} with the one  without introducing the barrier Lyapunov function, which was given as the control law (10.39) in \cite{Cai2022}, and is repeated as follows:
\begin{subequations}\label{eq.controller_example1}
\begin{align}
	u_i &= - k_i \rho_i(e_{vi}) e_{vi} + \Psi_i \eta_i  \\
	\dot{\eta}_i &= M_i \eta_i + N_i u_i
\end{align}
\end{subequations}
where $\rho_i = (e_{vi}^6 + 1), k_i = 200$ and the initial conditions are $\eta_i(0) = {\rm col}(0,0,0,0)$, $i = 1, \cdots, N$. The simulation results are shown in Figs. \ref{fig.ei_origin} and \ref{fig.yi_origin}.
It can be seen that the transient response of this control law does not satisfy the prescribed performance. 
\color{black}
Specifically, as shown in Fig. \ref{fig.yi_origin}, the trajectories of $y_3$ and $y_4$ violate their performance constraint boundaries at $t=2.9 s$. 
\color{black}

\section{Conclusion}
This article studied cooperative output regulation with prescribed performance for nonlinear uncertain multi‑agent systems. By combining the barrier Lyapunov function techniques, the distributed internal model principle, and the generalized Barbalat's Lemma, we have developed a time-varying distributed state‑feedback control law, which not only achieves asymptotic tracking and disturbance rejection for uncertain nonlinear multi-agent systems, but also keeps the transient responses of all error outputs in the prescribed regions.
The techniques developed in this article may also apply to some other types of nonlinear multi-agent systems such as nonlinear multi-agent systems with high relative degrees,  which will be our  future work.

\ifCLASSOPTIONcaptionsoff
  \newpage
\fi

\end{document}